\documentclass[a4paper,reqno]{amsart}

\usepackage{geometry}
\title{Tangent Bundles of Spaces of Submanifolds}
\author{Christian Blohmann}
\address{Max Planck Institute for Mathematics,
Vivatsgasse 7, 53111 Bonn, Germany}
\email{blohmann@mpim-bonn.mpg.de}

\author{Masaki Taho}
\address{Graduate School of Mathematical Sciences\\
The University of Tokyo, 3-8-1 Komaba, Meguro-ku, Tokyo 153-8914, Japan}
\email{taho@ms.u-tokyo.ac.jp}

\makeatletter
\@namedef{subjclassname@2020}{\textup{2020} Mathematics Subject Classification}
\makeatother

\usepackage{amsmath}
\usepackage{amssymb}
\usepackage{amsfonts}
\usepackage{mathrsfs}
\usepackage{amsthm}
\usepackage{mathtools}
\usepackage{tikz}

\usepackage[pagebackref]{hyperref}
\hypersetup{
  colorlinks=true,
  linkcolor=[rgb]{0.3,0.55,0.25},
  citecolor=[rgb]{0.164,0.39,0.77},
  urlcolor=[rgb]{0,0,1},
  pdftitle={Tangent Bundles of Spaces of Submanifolds},
  pdfauthor={Christian Blohmann and Masaki Taho}
}
\usepackage[nameinlink,capitalize,noabbrev]{cleveref}
\usepackage{thmtools}
\usepackage{thm-restate}

\newtheorem{thm}{Theorem}[section]
\newtheorem{prop}[thm]{Proposition}
\newtheorem{lemma}[thm]{Lemma}
\newtheorem{cor}[thm]{Corollary}

\theoremstyle{definition}
\newtheorem{defi}[thm]{Definition}
\newtheorem{ex}[thm]{Example}
\newtheorem{remark}[thm]{Remark}



\crefname{thm}{theorem}{theorems}
\Crefname{thm}{Theorem}{Theorems}
\crefname{prop}{proposition}{propositions}
\Crefname{prop}{Proposition}{Propositions}
\crefname{lemma}{lemma}{lemmas}
\Crefname{lemma}{Lemma}{Lemmas}
\crefname{cor}{corollary}{corollaries}
\Crefname{cor}{Corollary}{Corollaries}
\crefname{defi}{definition}{definitions}
\Crefname{defi}{Definition}{Definitions}
\crefname{ex}{example}{examples}
\Crefname{ex}{Example}{Examples}
\crefname{remark}{remark}{remarks}
\Crefname{remark}{Remark}{Remarks}
\crefname{equation}{equation}{equations}
\Crefname{equation}{Equation}{Equations}
\crefname{section}{section}{sections}
\Crefname{section}{Section}{Sections}
\crefname{subsection}{subsection}{subsections}
\Crefname{subsection}{Subsection}{Subsections}

\newcommand{\R}{\mathbb{R}}
\newcommand{\id}{\operatorname{id}}
\newcommand{\colim}{\operatorname*{colim}}
\newcommand{\Plot}{\operatorname{Plot}}
\newcommand{\plotdom}[1]{U_{#1}}
\newcommand{\supp}{\operatorname{supp}}
\newcommand{\ad}{\operatorname{ad}}

\begin{document}

\begin{abstract}
The space of closed embedded submanifolds of fixed dimension of a smooth manifold arises in the study of cobordism categories and moduli spaces of manifolds. It carries a natural diffeology that, by a result of Schommer-Pries, induces the Galatius--Randal-Williams topology when the ambient manifold is Euclidean. We conjecture that this diffeological space is elastic, so that it admits a Cartan calculus of vector fields and differential forms. In a first step, we show that its tangent space at every submanifold, compact or not, is canonically diffeomorphic to the space of smooth sections of the normal bundle. We further describe the diffeology of the tangent bundle and the linear structure of its fibers in terms of smooth families of normal sections along plots.
\end{abstract}

\maketitle

\section{Introduction}

Spaces of fixed-dimensional embedded submanifolds of a smooth manifold that are closed as subsets were used by Galatius~\cite[Section~6]{Gal11} and by Galatius and Randal-Williams~\cite[Section~2]{GRW10} to study the cobordism category of Galatius, Madsen, Tillmann, and Weiss~\cite{GMTW09}.
For a smooth manifold \(M\), let \(\Psi_d(M)\) be the space of such submanifolds of \(M\) of dimension \(d\) without boundary.
If one restricts to connected submanifolds of a fixed diffeomorphism type, the space of such submanifolds is a smooth manifold modeled, via tubular neighborhoods, on spaces of compactly supported sections of normal bundles; see the book of Kriegl and Michor~\cite[Theorem~44.1]{KM97}.
For Fr\'echet manifolds of compact submanifolds, see also Hamilton~\cite{Hamilton82} and Gay-Balmaz and Vizman~\cite{GayBalmazVizman14}.
In \(\Psi_d(M)\), however, the submanifolds need not have a fixed diffeomorphism type, and components may escape to infinity or appear from infinity.
For instance, if \(M=\R^m\) with \(d<m\), a \(d\)-dimensional sphere moved off to infinity approaches the empty submanifold.
Since the space of sections of the normal bundle of the empty submanifold is zero, there is no chart around the empty submanifold modeled on spaces of normal sections.

We therefore work with diffeological spaces.
Following the description of smooth families by total graphs in~\cite[Lemma~2.17]{GRW10}, we call a map \(p\colon\plotdom{p}\to\Psi_d(M)\) from an open subset \(\plotdom{p}\) of a Euclidean space a plot if its total graph \(\Gamma_p:=\{(u,x)\in\plotdom{p}\times M\mid x\in p(u)\}\) is a closed embedded submanifold of \(\plotdom{p}\times M\) and the projection \(\Gamma_p\to\plotdom{p}\) is a submersion.
These plots form a diffeology on \(\Psi_d(M)\) (\Cref{prop:grw-is-diffeology}).
Schommer-Pries gives a treatment of \(\Psi_d(M)\) using plots~\cite[Section~2.3]{SP24}.
We call the \(C^\infty\) topology constructed in~\cite[Section~2.1]{GRW10}, extended to general ambient manifolds by Randal-Williams~\cite[Theorem~3.3]{RW11}, the \emph{GRW topology}.
For Euclidean ambient spaces, the \(D\)-topology of this diffeology is the GRW topology, a result due to Schommer-Pries~\cite[Theorem~A.5]{SP24}.

A natural definition of the tangent functor on diffeological spaces is given by the pointwise left Kan extension of the tangent functor on manifolds~\cite{Blohmann24}. Explicitly, $TX$ is the colimit of the ordinary tangent manifolds of the domains of all plots of the diffeological space $X$. Other extensions of the tangent functor to diffeological spaces, such as right Kan extensions, are studied in~\cite{Taho26}. Diffeological spaces are called \emph{elastic} \cite[Definition~4.1 and Theorem~4.2]{Blohmann24} if the natural tangent functor satisfies the (pointwise) axioms of an abstract tangent structure \cite{Rosicky:1984, CockettCruttwell:2014}. As a consequence, there is a Cartan calculus of vector fields and differential forms on elastic diffeological spaces \cite{AintablianBlohmann:2026, Blohmann:2026}. The present work is motivated by the question of whether \(\Psi_d(M)\) is elastic. In a first step, we compute its tangent spaces and determine the diffeology of its full tangent bundle.

For a smooth fiber bundle \(F\to B\) of finite-dimensional manifolds, the tangent bundle of the space \(\Gamma^\infty(B,F)\) of smooth sections is given by the space of sections of the vertical tangent bundle \(VF\), regarded as a bundle over \(B\) via \(VF\to F\to B\)~\cite[Theorem~5.13]{Blohmann24}. For compact \(W\in\Psi_d(M)\), the part near \(W\) of a smooth one-parameter family \(c(t)\) with \(c(0)=W\) admits a normal-graph representation over \(W\) for all \(t\) in a common interval around \(0\). By analogy, one expects the tangent space of \(\Psi_d(M)\) at \(W\) to be the space \(\Gamma^\infty(W,\nu_W)\) of smooth sections of the quotient normal bundle \(\nu_W:=TM|_W/TW\).
When \(W\) is noncompact, however, the interval on which this holds near a point of \(W\) may shrink to zero as the point goes to infinity. Moreover, even when \(W\) is compact, such a family may have, for \(t\neq0\), components that leave every compact subset of \(M\) as \(t\to0\). The following theorem shows that neither phenomenon creates additional tangent vectors.

\begin{restatable*}{thm}{maintheorem}\label{thm:main}
Let \(M\) be a Hausdorff, second-countable, finite-dimensional smooth manifold without boundary, and let \(0\leq d\leq\dim M\).
Equip \(\Psi_d(M)\) with the diffeology of \Cref{def:grw-diffeology}.
For every \(W\in\Psi_d(M)\), without any compactness assumption on \(W\), the canonical normal derivative of \Cref{def:normal-derivative}
\[
  \Theta_W\colon \bigl(T\Psi_d(M)\bigr)_W
  \longrightarrow \Gamma^\infty(W,\nu_W),
  \qquad
  \nu_W:=TM|_W/TW,
\]
is a diffeomorphism of diffeological spaces, where the target carries the functional diffeology.
\end{restatable*}

The map \(\Theta_W\) is defined using only the quotient \(\nu_W\) and involves no choice of metric or tubular neighborhood.
A Riemannian metric and its orthogonal normal bundle enter only as auxiliary tools in the proof.
The main geometric step replaces a curve \(c\) of submanifolds with \(c(0)=W\) by a curve \(c_0\) of normal graphs over \(W\) that, on each compact subset of \(M\), agrees with \(c\) for all sufficiently small \(|t|\).
Straightening \(c_0\) to \(W\) by ambient diffeomorphisms turns \(c\) into a curve of the form \(\omega(t)=\widetilde\omega(t^3)\) with \(\widetilde\omega\) a plot, so \(c\) and \(c_0\) define the same tangent vector.
We prove in \Cref{sec:normal-derivative} that \(\Theta_W\) is bijective, and deduce from \Cref{thm:bundle} below that it is a diffeomorphism.

We next allow the submanifold to vary.
For a plot \(p\colon\plotdom{p}\to\Psi_d(M)\), the quotient normal bundles of the submanifolds \(p(u)\) form a smooth vector bundle \(\nu_p\), the \emph{relative normal bundle} of \(p\), over the total graph \(\Gamma_p\), with fiber \(T_xM/T_x(p(u))\) at \((u,x)\).
Thus a family of normal sections along \(p\) can be viewed as a section of \(\nu_p\), and we call the family smooth if this section is smooth.
The smooth families along plots of \(\Psi_d(M)\) are the plots of a diffeology on the disjoint union of the spaces \(\Gamma^\infty(W,\nu_W)\), and the full tangent bundle is identified with this space as follows.

\begin{restatable*}{thm}{bundletheorem}\label{thm:bundle}
Let \(M\) and \(d\) be as in \Cref{thm:main}, and write \(X:=\Psi_d(M)\).
Equip
\[
  E_d(M):=\coprod_{W\in X}\Gamma^\infty(W,\nu_W)
\]
with the diffeology of \Cref{def:normal-section-diffeology}, in which plots correspond to smooth sections of the relative normal bundles over the total graphs of plots of \(X\).
Let \(\pi_X\colon TX\to X\) and \(\Pi\colon E_d(M)\to X\) be the natural projections.
Then the canonical map
\[
  \Theta\colon TX\longrightarrow E_d(M),
  \qquad
  \Theta(\xi)
  :=\bigl(\pi_X(\xi),\Theta_{\pi_X(\xi)}(\xi)\bigr),
\]
is a diffeomorphism over \(X\).
\end{restatable*}

The main step in proving \Cref{thm:bundle} is to show that the inverse of \(\Theta\) is smooth.
To this end, we realize a smooth family of normal sections along a plot \(p\) as the normal derivative at \(t=0\) of a single plot \(q\colon\R\times\plotdom{p}\to\Psi_d(M)\) with \(q(0,-)=p\).
We construct this plot using a tubular neighborhood of \(\Gamma_p\) that preserves the \(\plotdom{p}\)-coordinate.

Since the natural tangent bundle is defined as a colimit, its fibers carry no vector-space structure a priori.
Using \Cref{thm:bundle}, we show that each tangent fiber carries a unique vector-space structure for which the differentials \(Tp\) of all plots \(p\) are fiberwise linear, and that the resulting addition and scalar multiplication are smooth (\Cref{cor:tangent-vector-operations}).

The paper is organized as follows.
\Cref{sec:preliminaries} recalls the relevant diffeological constructions and the tangent functor on spaces of smooth sections~\cite[Theorem~5.13]{Blohmann24}.
\Cref{sec:normal-derivative} defines the diffeology on \(\Psi_d(M)\) and the canonical normal derivative, and proves that each \(\Theta_W\) is bijective.
Its later subsections construct the controlled normal-graph model, perform the compactwise replacement, and use an ambient flow to complete the proof of bijectivity.
\Cref{sec:tangent-bundle} constructs the relative normal bundles, proves \Cref{thm:bundle}, and derives from it the diffeomorphism property of each \(\Theta_W\) and the linear structure on the tangent fibers.

\section{Diffeological preliminaries}\label{sec:preliminaries}

We recall the basic definitions of diffeological spaces and the tangent construction used below.
For general background on diffeological spaces, see the book of Iglesias-Zemmour~\cite{IglesiasZemmour13}.

\begin{defi}[{\cite[1.5]{IglesiasZemmour13}}]\label{def:diffeology}
Let \(X\) be a set. A \emph{parametrization} of \(X\) is a map \(U\to X\) where \(U\) is an open subset of \(\mathbb{R}^n\) for some \(n\in\mathbb{Z}_{\geq 0}\).
A \emph{diffeology} on \(X\) is a set of parametrizations \(\mathscr{D}_X\) (whose elements are called \emph{plots}) such that the following three axioms are satisfied:
\begin{description}
  \item[Covering] Every constant parametrization \(U\to X\) is a plot.
  \item[Locality] Let \(p\colon U\to X\) be a parametrization. If there is an open covering \(\{U_{\alpha}\}\) of \(U\) such that \({p|}_{U_{\alpha}}\in \mathscr{D}_X\) for all \(\alpha\), then \(p\) itself is a plot.
  \item[Smooth compatibility] For every plot \(p\colon U\to X\), every open set \(V\) in \(\mathbb{R}^m\), and every map \(f\colon V\to U\) that is smooth as a map between open subsets of Euclidean spaces, \(p\circ f\colon V\to X\) is also a plot.
\end{description}
A diffeological space is a set equipped with a diffeology.
We usually write \(X\) for the diffeological space \((X,\mathscr{D}_X)\).
\end{defi}

We denote the domain of a parametrization \(p\) by \(\plotdom{p}\).

\begin{defi}[{\cite[1.14]{IglesiasZemmour13}}]\label{def:smooth-map}
A map \(f\colon X\to Y\) between diffeological spaces is \emph{smooth} if for every plot \(p\colon \plotdom{p}\to X\), the composition \(f\circ p\) is a plot of \(Y\).
\end{defi}

\begin{ex}
If \(M\) is a smooth manifold, the set of all smooth maps \(U\to M\) from Euclidean open sets \(U\) forms a diffeology, called the \emph{standard diffeology} on \(M\).
\end{ex}

We equip every smooth manifold with its standard diffeology; with this diffeology, the smooth maps between manifolds are exactly the smooth maps in the usual sense.
Thus diffeological spaces and smooth maps form a category that contains smooth manifolds as a full subcategory.

\begin{defi}[{\cite[2.8]{IglesiasZemmour13}}]\label{def:d-topology}
Let \(X\) be a diffeological space.
The \emph{\(D\)-topology} \(\mathcal T_D\) on \(X\) is the topology in which a subset \(O\subset X\) is open if and only if \(p^{-1}(O)\) is open in \(\plotdom{p}\) for every plot \(p\colon\plotdom{p}\to X\).
Such a subset is called \emph{\(D\)-open}.
\end{defi}

The \(D\)-topology of a smooth manifold \(M\) with its standard diffeology agrees with its manifold topology, as observed by Christensen, Sinnamon, and Wu~\cite[Example~3.2(1)]{ChristensenSinnamonWu14}.

\begin{defi}[{\cite[1.57]{IglesiasZemmour13}}]\label{def:functional-diffeology}
Let \(X\) and \(Y\) be diffeological spaces.
The \emph{functional diffeology} on \(C^{\infty}(X,Y)\) is defined as follows:
a parametrization \(a\colon \plotdom{a}\to C^{\infty}(X,Y)\) is a plot if and only if the map
\[
  \ad(a)\colon \plotdom{a}\times X\to Y,
  \qquad
  (u,x)\mapsto a(u)(x),
\]
is smooth with respect to the product diffeology on \(\plotdom{a}\times X\).
We call \(\ad(a)\) the \emph{adjoint} of \(a\).
For a smooth map \(F\to B\) of diffeological spaces, the space \(\Gamma^\infty(B,F)\) of smooth sections carries the subset diffeology~\cite[1.33]{IglesiasZemmour13} inherited from \(C^\infty(B,F)\) with the functional diffeology.
\end{defi}

\begin{defi}[{\cite[Sections~3.2 and~4.1]{Blohmann24}}]\label{def:blohmann-tangent}
Let \(X\) be a diffeological space.
The objects of its plot category \(\Plot(X)\) are the plots \(p\colon\plotdom{p}\to X\), and a morphism from \(p\) to \(q\) is a smooth map \(f\colon\plotdom{p}\to\plotdom{q}\) such that \(p=q\circ f\).
The tangent bundle is the colimit in diffeological spaces
\[
  TX:=\colim_{(p\colon \plotdom{p}\to X)\in\Plot(X)}T\plotdom{p}
\]
together with the natural smooth map $TX \to X$ induced by the tangent-bundle projections \(T\plotdom{p}\to\plotdom{p}\). Concretely, \(TX\) is the quotient of the coproduct \(\coprod_pT\plotdom{p}\) by the colimit relation below, with the quotient of the coproduct diffeology (\cite[1.39 and~1.50]{IglesiasZemmour13}).
Thus a parametrization of \(TX\) is a plot if and only if it locally factors through the canonical map \(T\plotdom{p}\to TX\) of a single plot \(p\) via a smooth map, and by~\cite[1.39 and~1.51]{IglesiasZemmour13}, a map out of \(TX\) is smooth if and only if its composite with each of these canonical maps is smooth.
An element of its fiber over \(x\in X\) can be represented by a triple
\[
  [p,u,v],
  \qquad\text{where } u\in\plotdom{p},\ p(u)=x,\ v\in T_u\plotdom{p}.
\]
For a morphism \(f\colon p\to q\), the colimit relation is
\[
  [p,u,v]=[q,f(u),df_u(v)].
\]
We equip each fiber \((TX)_x\) with the subset diffeology induced from \(TX\), and we also write \(T_xX:=(TX)_x\).
For a smooth map \(f\colon X\to Y\), the induced smooth map \(Tf\colon TX\to TY\) is defined by
\[
  Tf([p,u,v]):=[f\circ p,u,v].
\]
We write \(0\in T_xX\) for the class \([c_x,*,0]\) of the zero tangent vector of the point plot \(c_x\colon\R^0\to X\) with value \(x\).
\end{defi}

Every tangent vector is the class of a curve: for \([p,u,v]\in TX\) and a smooth curve \(\gamma\colon\R\to\plotdom{p}\) with \(\gamma(0)=u\) and \(d\gamma_0(\partial_t)=v\), the colimit relation for the morphism \(\gamma\) from \(p\circ\gamma\) to \(p\) gives \([p,u,v]=[p\circ\gamma,0,\partial_t]\).

For a smooth fiber bundle \(\pi\colon F\to B\) of finite-dimensional manifolds, let \(\pi_{TF}\colon TF\to F\) be the tangent-bundle projection, and let \(VF:=\ker d\pi\) be the vertical tangent bundle.
We regard \(VF\) as a bundle over \(B\) through \(\pi\circ\pi_{TF}\).
The projection \(\pi_{TF}\) induces a map from \(\Gamma^\infty(B,VF)\) to \(\Gamma^\infty(B,F)\), whose fiber over a section \(s\) is \(\Gamma^\infty(B,s^*VF)\), where \(s^*VF\) denotes the pullback of the vector bundle \(VF\to F\).
Let \(J\colon T\Gamma^\infty(B,F)\to\Gamma^\infty(B,VF)\) be the map that sends the class \([a,0,\partial_t]\) of a path \(a\colon\R\to\Gamma^\infty(B,F)\) to the section \(b\mapsto\left.\frac{d}{dt}a(t)(b)\right|_{t=0}\).
The following theorem on spaces of smooth sections is the main tool in our proofs.

\begin{thm}[{\cite[Theorem~5.13]{Blohmann24}; \cite[Theorem~2.3.4 and Corollary~2.3.7]{BlohmannLFT24}}]\label{thm:blohmann-sections}
Let \(\pi\colon F\to B\) be a smooth fiber bundle of finite-dimensional manifolds.
Then \(J\) is a diffeomorphism over \(\Gamma^\infty(B,F)\).
For every smooth section \(s\colon B\to F\), it restricts to a diffeomorphism
\[
  T_s\Gamma^\infty(B,F)
  \cong \Gamma^\infty(B,s^*VF).
\]
\end{thm}

\begin{remark}\label{rem:blohmann-formula}
In terms of the representatives of \Cref{def:blohmann-tangent}, for a plot \(a\colon\plotdom{a}\to\Gamma^\infty(B,F)\), \(u\in\plotdom{a}\) and \(v\in T_u\plotdom{a}\), the map \(J\) is given by
\[
  J([a,u,v])(b)=d\ad(a)_{(u,b)}(v,0).
\]
Indeed, for a curve \(\gamma\) as after \Cref{def:blohmann-tangent}, we have \([a,u,v]=[a\circ\gamma,0,\partial_t]\). By the chain rule, it follows that
\[
  J([a,u,v])(b)=\left.\frac{d}{dt}\ad(a)(\gamma(t),b)\right|_{t=0}=d\ad(a)_{(u,b)}(v,0).
\]
These values lie in \(VF\) because \(\pi\circ\ad(a)=\operatorname{pr}_B\).
\end{remark}

\section{The normal derivative and the fiberwise theorem}\label{sec:normal-derivative}

\subsection{The space of submanifolds}\label{subsec:space-of-submanifolds}

Let \(M\) be a Hausdorff, second-countable, finite-dimensional smooth manifold without boundary, and let \(0\leq d\leq\dim M\).
The set \(\Psi_d(M)\) consists of closed, smoothly embedded \(d\)-dimensional submanifolds of \(M\) without boundary.
We allow the empty submanifold.
The word ``closed'' here is a condition on a subset of \(M\), not a compactness assumption.

\begin{defi}[{\cite[Lemma~2.17]{GRW10}}]\label{def:grw-diffeology}
For a parametrization \(p\colon \plotdom{p}\to\Psi_d(M)\), define its \emph{total graph} by
\[
  \Gamma_p:=\{(u,x)\in \plotdom{p}\times M\mid x\in p(u)\}.
\]
The parametrization \(p\) is a \emph{plot} if \(\Gamma_p\) is a closed embedded submanifold of \(\plotdom{p}\times M\) and the restriction of the first projection
\[
  \pi_p\colon\Gamma_p\longrightarrow \plotdom{p}
\]
is a submersion.
\end{defi}

\begin{prop}\label{prop:grw-is-diffeology}
The plots in \Cref{def:grw-diffeology} define a diffeology on \(\Psi_d(M)\).
\end{prop}

\begin{proof}
Schommer-Pries~\cite[Section~2.3]{SP24} omits the verification that these plots form a diffeology; we include it since the rest of the paper is built on this diffeology.
For a constant parametrization \(p\) with value \(W\), the total graph is \(\plotdom{p}\times W\), which is closed and embedded, and its projection to \(\plotdom{p}\) is a submersion.

Suppose that \(p\colon \plotdom{p}\to\Psi_d(M)\) is a plot and that \(f\colon V\to\plotdom{p}\) is smooth.
The total graph of \(p\circ f\) is the fiber product
\[
  V\mathbin{\times_{\plotdom{p}}}\Gamma_p=(f\times\id_M)^{-1}(\Gamma_p).
\]
Since \(\pi_p\) is a submersion, this fiber product is an embedded submanifold whose projection to \(V\) is again a submersion.
It is closed because \(\Gamma_p\) is closed.

Finally, for a parametrization \(p\colon\plotdom{p}\to\Psi_d(M)\), the embedded-submanifold and submersion conditions are local on \(\plotdom{p}\).
The closedness condition is local on \(\plotdom{p}\) as well, since a subset of \(\plotdom{p}\times M\) is closed if, for an open cover \(\{U_i\}\) of \(\plotdom{p}\), its intersection with each \(U_i\times M\) is closed in \(U_i\times M\).
The locality axiom follows.
\end{proof}

Throughout, we equip \(\Psi_d(M)\) with this diffeology.

\begin{remark}\label{rem:closed-graph}
The closedness condition in \Cref{def:grw-diffeology} is part of the graph criterion in~\cite[Lemma~2.17]{GRW10}.
Without closedness, the embedded-submanifold and submersion conditions alone admit families that are not continuous for the GRW topology.
For example, if \(V\subset M\) is a nonempty closed embedded \(d\)-dimensional submanifold, the family equal to \(V\) for \(t\neq0\) and to the empty submanifold for \(t=0\) has the nonclosed total graph \((\R\setminus\{0\})\times V\).
\end{remark}

\begin{prop}[{Schommer-Pries~\cite[Theorem~A.5]{SP24}}]\label{prop:grw-topology-comparison}
For every \(N\geq0\) and \(0\leq d\leq N\), the \(D\)-topology of \(\Psi_d(\R^N)\) with the diffeology of \Cref{def:grw-diffeology} agrees with the GRW topology.
\end{prop}

The submanifolds in a smooth family need not be diffeomorphic to each other, as the following two examples show.

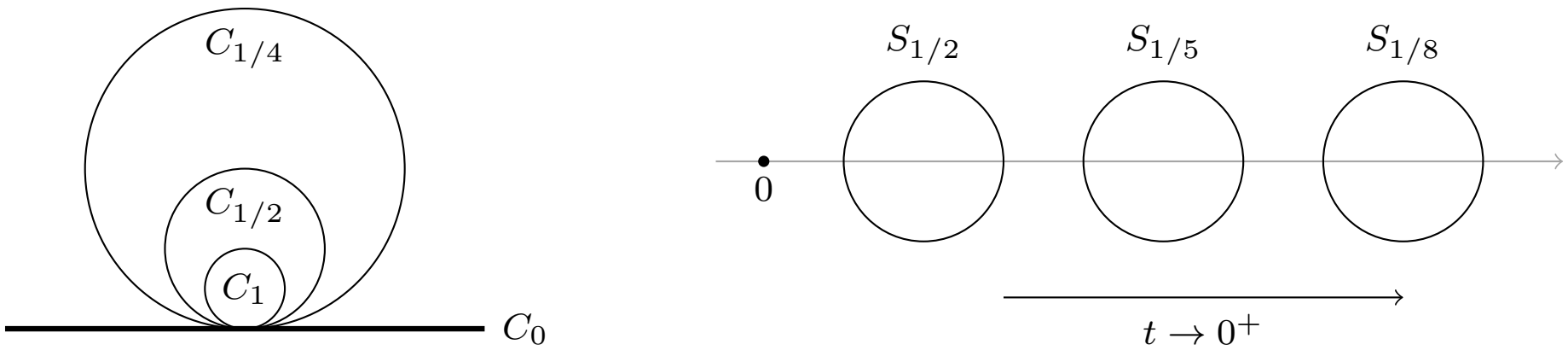
\begin{figure}[htbp]
\centering
\begin{tikzpicture}[scale=.62,font=\footnotesize]
  \draw (0,.5) circle (.5); \draw (0,1) circle (1); \draw (0,2) circle (2);
  \draw[very thick] (-3,0)--(3,0) node[right]{\(C_0\)};
  \node at (0,.5){\(C_1\)}; \node at (0,1.5){\(C_{1/2}\)}; \node at (0,3.5){\(C_{1/4}\)};
\end{tikzpicture}\hspace{3em}
\begin{tikzpicture}[scale=.62,font=\footnotesize]
  \draw[gray!70,->] (-.6,0)--(10,0);
  \fill (0,0) circle (2pt) node[below]{\(0\)};
  \foreach \c/\l in {2/S_{1/2},5/S_{1/5},8/S_{1/8}}{\draw (\c,0) circle (1); \node at (\c,1.45){\(\l\)};}
  \draw[->] (3,-1.7)--(8,-1.7) node[midway,below]{\(t\to0^+\)};
\end{tikzpicture}
\caption{The plots of \Cref{ex:circles} (left) and \Cref{ex:sphere} for \(d=1\) (right).}
\label{fig:plots}
\end{figure}

\begin{ex}\label{ex:circles}
For \(t\in\R\), let
\[
  C_t:=\{(x,y)\in\R^2\mid y=t(x^2+y^2)\}.
\]
For \(t\neq0\), this is the circle of radius \(1/(2|t|)\) centered at \((0,1/(2t))\), whereas \(C_0\) is the \(x\)-axis (\Cref{fig:plots}, left).
If the partial derivatives \(-2tx\) and \(1-2ty\) of \(y-t(x^2+y^2)\) with respect to \(x\) and \(y\) both vanish, then \(x=0\) and \(2ty=1\), which gives \(y-t(x^2+y^2)=y/2\neq0\).
Thus they do not vanish simultaneously at any point of \(C_t\).
The set of all solutions \((t,x,y)\) of \(y=t(x^2+y^2)\) is closed, and by the implicit function theorem it is locally of the form \((t,x,g(t,x))\) or \((t,g(t,y),y)\) with \(g\) smooth.
The projection to \(t\) is therefore a submersion, and \(t\mapsto C_t\) is a plot of \(\Psi_1(\R^2)\).
\end{ex}

\begin{ex}\label{ex:sphere}
Let \(e\in\R^{d+1}\) be a unit vector, and let
\[
  S_t:=\{x\in\R^{d+1}\mid\|tx-e\|^2=t^2\},
  \qquad t\in\R.
\]
For \(t\neq0\), this is the unit sphere centered at \(e/t\), which goes to infinity as \(t\to0\), whereas \(S_0=\varnothing\) (\Cref{fig:plots}, right).
The equation \(\|tx-e\|^2=t^2\) has no solution with \(t=0\), so the gradient \(2t(tx-e)\) of \(\|tx-e\|^2-t^2\) with respect to \(x\) is nonzero at every solution.
By the same argument as in \Cref{ex:circles}, \(t\mapsto S_t\) is a plot of \(\Psi_d(\R^{d+1})\).
\end{ex}

\subsection{The canonical normal derivative}\label{subsec:canonical-normal-derivative}

\begin{defi}[The canonical normal derivative]\label{def:normal-derivative}
Let \(W\in\Psi_d(M)\), and write \(\nu_W:=TM|_W/TW\) for its quotient normal bundle.
Let \([p,u,v]\in(T\Psi_d(M))_W\), where \(p\colon\plotdom{p}\to\Psi_d(M)\), and write
\[
  e_p\colon\Gamma_p\longrightarrow M
\]
for the second projection.
For each \(w\in W\), choose a lift \(\widetilde v_w\in T_{(u,w)}\Gamma_p\) satisfying
\[
  d\pi_p(\widetilde v_w)=v.
\]
The \emph{canonical normal derivative} is the section defined by
\[
  \Theta_W([p,u,v])(w)
  :=[de_p(\widetilde v_w)]\in T_wM/T_wW.
\]
For \(W=\varnothing\), this formula gives the unique empty section.
\Cref{prop:theta-smooth} shows that this section is smooth and independent of the representative and of the lifts.
\end{defi}

For a smooth map \(f\colon Y\to Z\) of manifolds, we write \(Df\colon TY\to f^*TZ\), \(\xi_y\mapsto(y,df_y(\xi_y))\), for the vector-bundle map over \(Y\) induced by its differential.

\begin{prop}\label{prop:theta-smooth}
For every \(W\in\Psi_d(M)\), the construction in \Cref{def:normal-derivative} defines a map
\[
  \Theta_W\colon(T\Psi_d(M))_W\longrightarrow\Gamma^\infty(W,\nu_W).
\]
\end{prop}

\begin{proof}
If \(W=\varnothing\), the target is a one-point space, so the assertion is immediate.
We may therefore assume that \(W\) is nonempty.

The map \(\pi_p\) is a submersion, so a lift \(\widetilde v_w\) exists.
At \((u,w)\), the kernel of \(d\pi_p\) is canonically identified with \(T_w(p(u))=T_wW\).
Thus two lifts differ by a vector whose image under \(de_p\) lies in \(T_wW\).
The class \([de_p(\widetilde v_w)]\) is therefore independent of the lift.
Since \(D\pi_p\) is a vector-bundle epimorphism, near each point of \(W\) the lifts can be chosen to depend smoothly on \(w\), and then \(w\mapsto[de_p(\widetilde v_w)]\) is smooth there.
By independence of the lift, this local expression is \(\Theta_W([p,u,v])\), which is therefore smooth on \(W\).

We next check compatibility with the colimit relation.
Let \(f\colon\plotdom{p}\to\plotdom{q}\) be a morphism from a plot \(p\) to a plot \(q\), so that \(p=q\circ f\), and define
\[
  \widehat f\colon\Gamma_p\longrightarrow\Gamma_q,
  \qquad
  \widehat f(u,x)=(f(u),x).
\]
The two projections satisfy
\[
  d\pi_q\circ d\widehat f=df\circ d\pi_p,
  \qquad
  de_q\circ d\widehat f=de_p.
\]
Thus \(d\widehat f(\widetilde v_w)\) lifts \(df(v)\) and gives the same normal class.
Consequently, \(\Theta_W\) is well defined.
\end{proof}

\subsection{A controlled normal-graph model}\label{subsec:normal-model}

To compute \((T\Psi_d(M))_W\) for \(W\in\Psi_d(M)\), we parametrize submanifolds near \(W\) by sections of a normal disk bundle through a tubular neighborhood, and compare \((T\Psi_d(M))_W\) with the tangent space of this section space, which \Cref{thm:blohmann-sections} identifies with the space of normal sections.
We begin with an elementary lemma on the radii of disk bundles.

\begin{lemma}\label{lem:variable-width}
Let \(E\to B\) be a smooth vector bundle over a paracompact smooth manifold \(B\), equipped with a continuous bundle metric, let \(\mathcal O\subset E\) be an open neighborhood of the zero section, and let \(b\colon B\to(0,\infty)\) be continuous.
There is a positive smooth function \(\delta\colon B\to(0,\infty)\) such that \(\delta\leq b\) and
\[
  \{v\in E_w\mid w\in B,\ \|v\|<\delta(w)\}\subset\mathcal O.
\]
\end{lemma}

\begin{proof}
Every point of \(B\) has an open neighborhood \(U\) and a constant \(c>0\) such that \(c<b(w)\) and \(\{v\in E_w\mid\|v\|<c\}\subset\mathcal O\) for every \(w\in U\).
Indeed, in a local trivialization, over a compact neighborhood of the point, the norm induced by the bundle metric is bounded below by a positive multiple of the Euclidean norm, and the open set \(\mathcal O\) contains the product of a neighborhood of the point with a Euclidean ball around zero.
Choose such an open cover \(\{U_i\}\) of \(B\) with constants \(c_i\), choose a locally finite smooth partition of unity \(\{\phi_i\}\) subordinate to it, and set \(\delta:=\tfrac12\sum_i\phi_ic_i\).
Local finiteness makes \(\delta\) smooth, and \(\delta\) is positive.
At each \(w\), an index \(j\) maximizing \(c_j\) among the finitely many indices with \(\phi_j(w)>0\) satisfies \(w\in U_j\) and \(\delta(w)\leq c_j/2<c_j\).
Hence we have \(\delta(w)<b(w)\) and \(\{v\in E_w\mid\|v\|<\delta(w)\}\subset\mathcal O\).
\end{proof}

For the controlled normal-graph construction, fix a nonempty \(W\in\Psi_d(M)\).
Choose a Riemannian metric \(g\) on \(M\), let \(N=N^gW\) be the orthogonal normal bundle, and write \(\|\cdot\|\) for its fiberwise norm.
The quotient map restricts to a vector-bundle isomorphism
\[
  \Lambda\colon N\xrightarrow{\cong}\nu_W.
\]

If \(W\) is noncompact, the projection of an arbitrary tubular neighborhood may send points of a fixed compact subset of \(M\) to points of \(W\) arbitrarily far out; then the images of sections need not be closed in \(M\).
The next lemma constructs a tubular neighborhood for which this cannot happen.

\begin{lemma}\label{lem:controlled-tube}
For a positive smooth function \(\varrho\colon W\to(0,\infty)\), write
\[
  \mathcal N_\varrho
  :=\{v_w\in N_w\mid\|v_w\|<\varrho(w)\}.
\]
There exist a positive smooth function \(\varrho\colon W\to(0,\infty)\) and a tubular embedding \(\tau\colon\mathcal N_\varrho\to M\) such that the following hold, where \(\mathcal U:=\tau(\mathcal N_\varrho)\) and \(r\colon\mathcal U\to W\) is the tubular projection.
\begin{enumerate}
  \item For every \(w\in W\), the embedding \(\tau\) satisfies \(\tau(0_w)=w\), and its derivative in the normal fiber \(N_w\) at \(0_w\) is the natural inclusion \(N_w\hookrightarrow T_wM\).
  \item For every compact subset \(K\subset M\), the set \(r(K\cap\mathcal U)\) has compact closure in \(W\).
\end{enumerate}
\end{lemma}

\begin{proof}
Restricting the Riemannian exponential map to a suitable open neighborhood \(\mathcal N_0\subset N\) of the zero section gives a tubular embedding \(\tau_0\colon\mathcal N_0\to M\); see the book of Kosi\'nski~\cite[Chapter~III, Section~2, Theorem~(2.2)]{Kosinski93}.
Since the differential of the exponential map at the origin of \(T_wM\) is the identity, the derivative of \(\tau_0\) in each normal fiber along the zero section is the natural inclusion \(N_w\hookrightarrow T_wM\).
Since \(M\) is second countable, there is a smooth function
\[
  h\colon M\longrightarrow[1,\infty)
\]
whose sublevel sets \(\{h\leq c\}\) are all compact (a \emph{proper smooth exhaustion function}; see the book of Lee~\cite[Proposition~2.28]{Lee13}).
The restriction \(h|_W\) is proper because \(W\) is closed in \(M\).

The open set
\[
  \mathcal O
  :=\{v_w\in\mathcal N_0\mid
  h(\tau_0(v_w))>\tfrac12h(w)\}
\]
contains the zero section.
By \Cref{lem:variable-width}, applied to the vector bundle \(N\to W\) with \(b=1\), there is a positive smooth function \(\varrho\colon W\to(0,\infty)\) with \(\mathcal N_\varrho\subset\mathcal O\).
Set \(\tau=\tau_0|_{\mathcal N_\varrho}\).

For~(2), let \(K\subset M\) be compact. For \(K=\varnothing\), the assertion is immediate, so assume that \(K\) is nonempty.
If \(x=\tau(v_w)\in K\cap\mathcal U\), then \(v_w\in\mathcal N_\varrho\subset\mathcal O\), and the defining inequality of \(\mathcal O\) gives
\[
  h(w)\leq2h(x)\leq2\sup_K h.
\]
It follows that \(r(K\cap\mathcal U)\) lies in a compact sublevel set of the proper function \(h|_W\), which proves the required relative compactness.
\end{proof}

Each section \(s\) of \(\mathcal N_\varrho\) gives a submanifold \(\tau(s(W))\) near \(W\); the following proposition shows that it lies in \(\Psi_d(M)\) and depends smoothly on \(s\).
It is stated for general \(W\), \(N\), and \(\tau\), so that it also applies to the relative tubular neighborhoods used in \Cref{sec:tangent-bundle}.

\begin{prop}\label{prop:e-smooth}
Let \(W\subset M\) be a closed embedded \(d\)-dimensional submanifold, let \(b\colon N\to W\) be a smooth vector bundle, and let \(\Omega\subset N\) be an open neighborhood of the zero section.
Suppose that \(\tau\colon\Omega\to M\) is an open embedding satisfying \(\tau(0_w)=w\) for all \(w\in W\).
Write \(\mathcal U:=\tau(\Omega)\) and \(r:=b\circ\tau^{-1}\colon\mathcal U\to W\), and assume that \(r(K\cap\mathcal U)\) has compact closure in \(W\) for every compact subset \(K\subset M\).
Then the normal-graph map
\[
  \mu\colon\Sigma:=\Gamma^\infty(W,\Omega)\longrightarrow\Psi_d(M),
  \qquad
  \mu(s):=\tau(s(W)),
\]
is well defined and smooth.
Moreover, for every plot \(a\colon\plotdom{a}\to\Sigma\), the map
\[
  F_a\colon\plotdom{a}\times W\longrightarrow\plotdom{a}\times M,
  \qquad
  F_a(z,w):=(z,\tau(a(z)(w))),
\]
is a closed embedding whose image is the total graph of \(\mu\circ a\).
\end{prop}

\begin{proof}
Let \(a\colon\plotdom{a}\to\Sigma\) be a plot, and let
\[
  \ad(a)\colon\plotdom{a}\times W\longrightarrow\Omega
\]
be its smooth adjoint.
The total graph of \(\mu\circ a\) is the image of the smooth map \(F_a\) in the statement.
This map is injective because its first component and the tubular projection recover \((z,w)\).
It is also an immersion.
Indeed, if \(dF_a(\xi,\eta)=0\), the first component gives \(\xi=0\), while differentiating the identity
\[
  r\bigl(\tau(\ad(a)(z,w))\bigr)=w
\]
in the \(W\)-direction gives \(\eta=0\).

To see that \(F_a\) is proper, let \(C\subset\plotdom{a}\times M\) be compact.
Its inverse image is contained in
\[
  \operatorname{pr}_{\plotdom{a}}(C)\times
  \overline{r\bigl(\operatorname{pr}_M(C)\cap\mathcal U\bigr)},
\]
which is compact by assumption.
Since \(C\) is closed, the subset \(F_a^{-1}(C)\) is closed in this compact set and is therefore compact.
Thus \(F_a\) is a proper injective immersion and hence a closed embedding by~\cite[Proposition~4.22 and Theorem~A.57]{Lee13}.
The projection of the image to \(\plotdom{a}\) corresponds under \(F_a\) to the submersion \(\plotdom{a}\times W\to\plotdom{a}\).
Thus the total graph of \(\mu\circ a\) is a closed embedded submanifold of \(\plotdom{a}\times M\) whose projection to \(\plotdom{a}\) is a submersion.
For a constant plot with value \(s\), this shows that \(\mu(s)=\tau(s(W))\) is a closed embedded \(d\)-dimensional submanifold of \(M\), so \(\mu\) is well defined.
For a general plot \(a\), it shows that \(\mu\circ a\) is a plot of \(\Psi_d(M)\), so \(\mu\) is smooth.
\end{proof}

We now return to the controlled tube of \Cref{lem:controlled-tube}.
Applying \Cref{prop:e-smooth} to it, we obtain the well-defined smooth normal-graph map
\[
  \mu\colon\Sigma:=\Gamma^\infty(W,\mathcal N_\varrho)\longrightarrow\Psi_d(M),
  \qquad
  \mu(s):=\tau(s(W)).
\]
The rescaling \(v_w\mapsto v_w/\varrho(w)\) identifies \(\mathcal N_\varrho\to W\) with the open unit-disk bundle of \(N\), so it is a smooth fiber bundle.
We use the canonical identification \(0_W^*V(\mathcal N_\varrho)\cong N\), under which \(v_w\in N_w\) corresponds to the vertical tangent vector \(\left.\frac{d}{dt}(t v_w)\right|_{t=0}\).
Applying \Cref{thm:blohmann-sections} at the zero section \(0_W\) gives a diffeomorphism
\[
  \theta_\Sigma\colon T_{0_W}\Sigma
  \xrightarrow{\cong}\Gamma^\infty(W,N).
\]
Postcomposition \(\Lambda_*\) with the isomorphism \(\Lambda\colon N\to\nu_W\) is a diffeomorphism for the functional diffeologies, with inverse given by postcomposition with \(\Lambda^{-1}\).
We therefore obtain a diffeomorphism
\[
  \overline\theta_\Sigma
  :=\Lambda_*\circ\theta_\Sigma
  \colon T_{0_W}\Sigma
  \xrightarrow{\cong}\Gamma^\infty(W,\nu_W).
\]

\begin{prop}\label{prop:induction}
The restriction of the tangent map of \(\mu\) satisfies
\[
  \Theta_W\circ T_{0_W}\mu=\overline\theta_\Sigma.
\]
Consequently, the map
\[
  T_{0_W}\mu\colon T_{0_W}\Sigma
  \longrightarrow\bigl(T\Psi_d(M)\bigr)_W
\]
is injective.
\end{prop}

\begin{proof}
Represent a tangent vector in \(T_{0_W}\Sigma\) by \([a,u,v]\), where \(a\colon\plotdom{a}\to\Sigma\) is a plot with \(a(u)=0_W\), and let \(\ad(a)\colon\plotdom{a}\times W\to\mathcal N_\varrho\) be its adjoint.
The total graph of \(\mu\circ a\) is parametrized by
\[
  (z,w)\longmapsto(z,\tau(\ad(a)(z,w))).
\]
By \Cref{prop:e-smooth}, this map is a diffeomorphism onto the total graph, so the image of \((v,0)\in T_u\plotdom{a}\oplus T_wW\) under its differential lifts \(v\) through the projection of the graph to \(\plotdom{a}\).
By \Cref{lem:controlled-tube}, the \(M\)-component of this lift, taken modulo \(T_wW\), is the image under \(\Lambda\) of the vertical derivative
\[
  d\ad(a)_{(u,w)}(v,0)\in N_w.
\]
By \Cref{rem:blohmann-formula}, this is precisely the value at \(w\) of \(\overline\theta_\Sigma([a,u,v])\), and the compatibility formula follows.
Since \(\overline\theta_\Sigma\) is bijective, \(T_{0_W}\mu\) is injective.
\end{proof}

It remains to prove that the map \(T_{0_W}\mu\) is surjective; then \(\Theta_W=\overline\theta_\Sigma\circ(T_{0_W}\mu)^{-1}\) is bijective.
The main difficulty in proving this surjectivity is to control the behavior of families at infinity.

\subsection{Compactwise normal replacement}\label{subsec:replacement}

In what follows, \(I\subset\mathbb{R}\) denotes an open interval containing zero and may be shrunk when necessary.

\begin{defi}[Compactwise stationary curves]\label{def:compactwise-stationary}
For \(W\in\Psi_d(M)\), a curve plot \(\omega\colon I\to\Psi_d(M)\) with \(\omega(0)=W\) is \emph{compactwise stationary at zero} if, for every compact subset \(K\subset M\), there is \(\varepsilon_K>0\) such that
\[
  \omega(t)\cap K=W\cap K
  \qquad\text{whenever }|t|<\varepsilon_K.
\]
\end{defi}

\begin{lemma}\label{lem:stationary-zero}
Let \(W\in\Psi_d(M)\), and let \(\omega\colon I\to\Psi_d(M)\) be a curve plot with \(\omega(0)=W\) that is compactwise stationary at zero.
There are an open interval \(J\) containing zero and a plot \(\widetilde\omega\colon J\to\Psi_d(M)\) such that \(\omega(t)=\widetilde\omega(t^3)\) and \(\widetilde\omega(0)=W\).
In particular, the tangent class of \(\omega\) satisfies
\[
  [\omega,0,\partial_t]=0
  \qquad\text{in }\bigl(T\Psi_d(M)\bigr)_W.
\]
\end{lemma}

\begin{proof}
Let \(J=\{t^3\mid t\in I\}\), which is again an open interval, and define a parametrization \(\widetilde\omega\colon J\to\Psi_d(M)\) by
\[
  \widetilde\omega(z)=\omega(\sqrt[3]{z}).
\]
We claim that \(\widetilde\omega\) is a plot.
Away from \(z=0\), its total graph is obtained from the total graph of \(\omega\) by a diffeomorphic change of parameter.

Consider a point \((0,x)\in J\times M\).
Choose an open neighborhood \(V\) of \(x\) with compact closure.
Compactwise stationarity applied to \(\overline V\) gives \(\delta>0\) such that \(\widetilde\omega(z)\cap V=W\cap V\) for \(|z|<\delta\).
Hence the total graph of \(\widetilde\omega\) meets \((-\delta,\delta)\times V\) in \((-\delta,\delta)\times(W\cap V)\); this is a closed embedded submanifold of \((-\delta,\delta)\times V\) with submersive projection to \((-\delta,\delta)\).
Since the conditions in \Cref{def:grw-diffeology} can be checked locally on \(J\times M\), \(\widetilde\omega\) is a plot.

The factorization \(\omega(t)=\widetilde\omega(t^3)\) and the colimit relation now give
\[
  [\omega,0,\partial_t]
  =[\widetilde\omega,0,d(t\mapsto t^3)_0(\partial_t)]
  =[\widetilde\omega,0,0]
  =0.
\]
For the last equality, the constant point plot at \(W\) maps to \(\widetilde\omega\) by the map from a point to \(0\in J\), which sends its zero tangent vector to \(0\in T_0J\).
\end{proof}

From now on, \(W\) is the nonempty submanifold fixed in \Cref{subsec:normal-model}, with the controlled tube \(\tau\) of \Cref{lem:controlled-tube}. Let \(c\colon I\to\Psi_d(M)\) be an arbitrary curve plot with \(c(0)=W\), and let \(\Gamma_c\subset I\times M\) be its total graph.
Consider the smooth map
\[
  \overline r\colon\Gamma_c\cap(I\times\mathcal U)
  \longrightarrow I\times W,
  \qquad
  \overline r(t,x)=(t,r(x)).
\]

\begin{lemma}\label{lem:local-normal-graph}
There are open neighborhoods \(\mathcal V\subset\Gamma_c\cap(I\times\mathcal U)\) and \(\Omega\subset I\times W\) of \(\{0\}\times W\), and a smooth map \(s^{\mathrm{loc}}\colon\Omega\to\mathcal N_\varrho\), such that \(\overline r|_{\mathcal V}\colon\mathcal V\to\Omega\) is a diffeomorphism with inverse
\[
  (t,w)\longmapsto\bigl(t,\tau(s^{\mathrm{loc}}(t,w))\bigr).
\]
In particular, \(s^{\mathrm{loc}}\) satisfies \(s^{\mathrm{loc}}(0,w)=0_w\) and \(s^{\mathrm{loc}}(t,w)\in N_w\).
\end{lemma}

\begin{proof}
At \((0,w)\), the kernel of the differential of \(\Gamma_c\to I\) is \(T_wW\), and \(dr\) restricts to the identity on \(T_wW\).
It follows by a dimension count that \(d\overline r_{(0,w)}\) is an isomorphism.
The inverse function theorem supplies a smooth local inverse \(\sigma_w\) of \(\overline r\) over a product neighborhood
\[
  B_w=(-\varepsilon_w,\varepsilon_w)\times V_w
\]
of \((0,w)\); after shrinking \(V_w\), it satisfies \(\sigma_w(0,z)=(0,z)\) for \(z\in V_w\).

We show that these local inverses glue.
Fix two of them, \(\sigma_w\) and \(\sigma_{w'}\), and let \(E\) be the set of points of \(B_w\cap B_{w'}\) at which they agree.
The set \(E\) is open: if \(\sigma_w(p)=\sigma_{w'}(p)\), then near \(p\) both maps take values in a neighborhood of this point on which \(\overline r\) is injective, and both satisfy \(\overline r\circ\sigma=\id\).
The set \(E\) is closed in \(B_w\cap B_{w'}\), since \(\Gamma_c\) is Hausdorff.
With \(\varepsilon:=\min\{\varepsilon_w,\varepsilon_{w'}\}\), we have \(B_w\cap B_{w'}=(-\varepsilon,\varepsilon)\times(V_w\cap V_{w'})\).
Each of its connected components is \((-\varepsilon,\varepsilon)\times C\) for a connected component \(C\) of \(V_w\cap V_{w'}\), and contains the points \((0,z)\) with \(z\in C\), at which both inverses equal \((0,z)\).
Hence \(E=B_w\cap B_{w'}\).
The local inverses define a smooth inverse to \(\overline r\) over an open neighborhood \(\Omega\) of \(\{0\}\times W\).
Their images form the open neighborhood \(\mathcal V\), and the normal component of the inverse is the required map \(s^{\mathrm{loc}}\).
\end{proof}

The noncompactness of \(W\) is reflected in the fact that \(\Omega\) need not contain a product \((-\varepsilon,\varepsilon)\times W\).

We now use a variable-width cutoff to turn the local graph into a global section curve.

\begin{prop}\label{prop:normal-replacement}
There is a curve plot \(S\colon I\to\Sigma\) with the following properties.
\begin{enumerate}
  \item \(S(0)=0_W\), and \(\|S(t)(w)\|<\varrho(w)/8\) for all \(t\in I\) and \(w\in W\).
  \item Its normal derivative agrees with that of \(c\):
  \[
    \overline\theta_\Sigma([S,0,\partial_t])
    =\Theta_W([c,0,\partial_t]).
  \]
  \item For every compact subset \(K\subset M\), there is \(\varepsilon_K>0\) such that
  \[
    c(t)\cap K=\mu(S(t))\cap K
    \qquad\text{whenever }|t|<\varepsilon_K.
  \]
  \item For every \(t\neq0\), the section \(S(t)\) has compact support.
\end{enumerate}
\end{prop}

\begin{proof}
Choose a proper smooth exhaustion function \(h_W\colon W\to[1,\infty)\), and consider the open neighborhood
\[
  \Omega_{\mathrm{good}}
  :=\{(t,w)\in\Omega\mid
  \|s^{\mathrm{loc}}(t,w)\|<\tfrac18\varrho(w)\}
\]
of \(\{0\}\times W\).
Apply \Cref{lem:variable-width} to the trivial line bundle \(\R\times W\to W\) with the absolute value, the open neighborhood \(\Omega_{\mathrm{good}}\) of its zero section, and the positive function \(w\mapsto(1+h_W(w))^{-1}\).
The resulting positive smooth function \(\delta\colon W\to(0,\infty)\) has the following three properties:
\begin{align*}
  |t|<\delta(w)&\Longrightarrow(t,w)\in\Omega,\\
  |t|<\delta(w)&\Longrightarrow
    \|s^{\mathrm{loc}}(t,w)\|<\tfrac18\varrho(w),\\
  \delta(w)&\leq\frac{1}{1+h_W(w)}.
\end{align*}
In particular, every positive superlevel set \(\{w\in W\mid\delta(w)\geq a\}\), for \(a>0\), is compact.
Indeed, it is closed, and \(\delta(w)\geq a\) implies \(h_W(w)\leq a^{-1}-1\), so it lies in a compact sublevel set of \(h_W\).

Choose a smooth function \(\chi\colon\R\to[0,1]\) that equals \(1\) on \([-1/2,1/2]\) and equals \(0\) outside \((-3/4,3/4)\).
Define the curve \(S\colon I\to\Sigma\) by
\[
  S(t)(w):=
  \begin{cases}
    \chi\!\left(t/\delta(w)\right)s^{\mathrm{loc}}(t,w),
      &|t|<\delta(w),\\
    0_w,&|t|\geq\delta(w).
  \end{cases}
\]
The cutoff vanishes on a neighborhood of the locus \(|t|=\delta(w)\), so the adjoint \((t,w)\mapsto S(t)(w)\) is smooth.
By the choice of \(\delta\), we have \(\|s^{\mathrm{loc}}(t,w)\|<\varrho(w)/8\) whenever \(|t|<\delta(w)\).
Since \(0\leq\chi\leq1\), it follows that \(\|S(t)(w)\|<\varrho(w)/8\).
In particular, this adjoint takes values in \(\mathcal N_\varrho\).
Thus \(S\) is a plot of \(\Sigma\), and its value at zero is \(0_W\).

For each fixed \(w\), the cutoff is identically one for all sufficiently small \(t\).
It follows that
\[
  \left.\frac{d}{dt}S(t)(w)\right|_{t=0}=\partial_ts^{\mathrm{loc}}(0,w).
\]
On the other hand, by \Cref{lem:local-normal-graph}, the curve \(t\mapsto(t,\tau(s^{\mathrm{loc}}(t,w)))\) lies in \(\Gamma_c\) for small \(|t|\), and its velocity at \(t=0\) lifts \(\partial_t\).
By \Cref{lem:controlled-tube}, the \(M\)-component of this velocity is \(\partial_ts^{\mathrm{loc}}(0,w)\in N_w\subset T_wM\).
The definitions of \(\Theta_W\) and \(\overline\theta_\Sigma\) now give the second assertion.

We next prove compactwise agreement.
Let \(K\subset M\) be compact.
Since \(\mathcal V\) is an open neighborhood of \(\{0\}\times W\) in \(\Gamma_c\), compactness of \(K\) and closedness of \(\Gamma_c\) give \(\varepsilon_1>0\) such that
\[
  \Gamma_c\cap((-\varepsilon_1,\varepsilon_1)\times K)
  \subset\mathcal V.
\]
Otherwise, there would be a sequence of points of \(\Gamma_c\setminus\mathcal V\) whose parameters converge to zero and whose ambient components lie in \(K\); a convergent subsequence and closedness of \(\Gamma_c\) would give a limit point in \(\{0\}\times W\subset\mathcal V\); since \(\mathcal V\) is open in \(\Gamma_c\), the subsequence would eventually lie in \(\mathcal V\), which is a contradiction.

By \Cref{lem:controlled-tube}, the subset
\[
  L:=\overline{r(K\cap\mathcal U)}
\]
is compact in \(W\).
If \(L\) is nonempty, set \(\varepsilon_2=\tfrac12\min_L\delta>0\), and otherwise choose any \(\varepsilon_2>0\).
In either case, we have
\[
  |t|<\varepsilon_2\text{ and }w\in L
  \quad\Longrightarrow\quad
  |t|/\delta(w)\leq\tfrac12.
\]
Let \(|t|<\min(\varepsilon_1,\varepsilon_2)\).
For \(x\) in \(c(t)\cap K\) or in \(\mu(S(t))\cap K\), we have \(x\in\mathcal U\) (by the choice of \(\varepsilon_1\) in the first case), which gives \(r(x)\in L\).
For \(w\in L\), we have \(|t|<\delta(w)\) and \(\chi(t/\delta(w))=1\), which gives \(S(t)(w)=s^{\mathrm{loc}}(t,w)\). By \Cref{lem:local-normal-graph}, both intersections consist of the points \(\tau(s^{\mathrm{loc}}(t,w))\), \(w\in L\), that lie in \(K\), which proves the third assertion.

Finally, if \(t\neq0\) and \(S(t)(w)\neq0\), then we have \(\delta(w)>4|t|/3\).
Hence, after taking closures, we obtain
\[
  \supp S(t)
  \subset\{w\in W\mid\delta(w)\geq4|t|/3\}.
\]
The set on the right is compact, which proves the fourth assertion.
\end{proof}

\subsection{Ambient straightening and surjectivity}\label{subsec:straightening}

Write \(c_0=\mu\circ S\), where \(S\) is the replacement from \Cref{prop:normal-replacement}.
We first straighten \(c_0(t)\) to \(W\) by a smoothly parametrized family of ambient diffeomorphisms.

\begin{lemma}\label{lem:ambient-straightening}
There is a smooth family of diffeomorphisms \(A_t\colon M\to M\), with smooth inverse family \(B_t=A_t^{-1}\), such that
\[
  A_0=\id_M,
  \qquad
  A_t(c_0(t))=W.
\]
Moreover, for every compact subset \(K\subset M\), there is a compact subset \(K'\subset M\) satisfying
\[
  A_t^{-1}(K)\subset K'
  \qquad\text{for every }t\in I.
\]
\end{lemma}

\begin{proof}
Choose a smooth cutoff \(\beta\colon[0,\infty)\to[0,1]\) such that
\[
  \beta(s)=1\quad\text{for }s\leq1/16,
  \qquad
  \beta(s)=0\quad\text{for }s\geq1/4.
\]
On the total space of \(N\), define a vector field along the fibers \(N_w\), depending smoothly on \(t\), by
\[
  \widehat Z_t(v_w)
  :=-\beta\!\left(\frac{\|v_w\|^2}{\varrho(w)^2}\right)S(t)(w)
  \in T_{v_w}N_w\cong N_w.
\]
The squared norm makes this formula smooth along the zero section.
The vector field vanishes when \(\|v_w\|\geq\varrho(w)/2\).
Set
\[
  D_{1/2}:=\{v_w\in N_w\mid\|v_w\|\leq\varrho(w)/2\}.
\]
By \Cref{lem:controlled-tube}, for every compact subset \(K\subset M\), the inverse image of \(K\) under \(\tau|_{D_{1/2}}\colon D_{1/2}\to M\) is a closed subset of the compact disk bundle \(D_{1/2}|_{\overline{r(K\cap\mathcal U)}}\), so \(\tau|_{D_{1/2}}\) is proper.
Since a proper map into a manifold is closed, \(\tau(D_{1/2})\) is closed in \(M\).
The pushforward of \(\widehat Z_t|_{\mathcal N_\varrho}\) is supported in \(\tau(D_{1/2})\subset\mathcal U\), which is closed in \(M\) and independent of \(t\), and hence the family extends smoothly by zero to vector fields \(Z_t\) on \(M\).

For \(t\neq0\), \Cref{prop:normal-replacement} shows that \(S(t)\) has compact support.
The field \(Z_t\) then has compact support because it is supported in the compact set \(\tau(D_{1/2}|_{\supp S(t)})\).
For \(t=0\), the field is zero.
Thus every \(Z_t\) is complete.
Applying the fundamental theorem on flows~\cite[Theorem~9.12]{Lee13} to the vector field \((t,x)\mapsto(0,Z_t(x))\) on \(I\times M\) gives a smooth maximal flow on an open subset of \(I\times\R\times M\); it does not change \(t\) and, for each \(t\), is the flow of \(Z_t\).
Completeness of every \(Z_t\) makes this domain all of \(I\times\R\times M\), so we obtain a smooth flow
\[
  \Phi\colon I\times\R\times M\longrightarrow M,
\]
where \(\Phi(t,\sigma,-)\) is the time-\(\sigma\) flow of \(Z_t\).
Define
\[
  A_t:=\Phi(t,1,-),
  \qquad
  B_t:=\Phi(t,-1,-).
\]
These maps form smooth inverse families with \(A_0=\id_M\).

By \Cref{prop:normal-replacement}, we have \(\|S(t)(w)\|<\varrho(w)/8\).
Along the segment from \(S(t)(w)\) to \(0_w\), the cutoff \(\beta\) is one, so the flow line of \(\widehat Z_t\) starting at \(S(t)(w)\) is
\[
  \sigma\longmapsto(1-\sigma)S(t)(w),
  \qquad 0\leq\sigma\leq1.
\]
It follows that \(A_t(\tau(S(t)(w)))=w\), which gives \(A_t(c_0(t))=W\).

We record the control needed below.
Set \(C:=\tau(D_{1/2})\).
Since \(Z_t\) vanishes on \(M\setminus C\), each flow map \(\Phi(t,\sigma,-)\) fixes that complement pointwise.
Being bijective, it maps \(C\) onto itself, and hence also maps \(\mathcal U\) onto itself.
For \(x\in\mathcal U\), verticality gives
\[
  \frac{d}{d\sigma}r\bigl(\Phi(t,\sigma,x)\bigr)
  =dr_{\Phi(t,\sigma,x)}
    \bigl(Z_t(\Phi(t,\sigma,x))\bigr)
  =0.
\]
Thus every flow line starting in \(\mathcal U\) stays in the same fiber of \(r\).

Let \(K\subset M\) be compact and set
\[
  L:=\overline{r(K\cap\mathcal U)}.
\]
This set is compact by \Cref{lem:controlled-tube}.
The closed disk bundle
\[
  D_L:=\{v_w\in N_w\mid w\in L,
  \ \|v_w\|\leq\tfrac34\varrho(w)\}
\]
is compact, and so is
\[
  K':=K\cup\tau(D_L).
\]
Let \(y\in M\) satisfy \(A_t(y)\in K\).
If \(y\notin C\), then \(y=A_t(y)\in K\).
If \(y\in C\), its flow line stays in the fiber of \(r\) through \(y\), and its endpoint \(A_t(y)\) lies in \(K\cap\mathcal U\).
Thus the base point \(r(y)=r(A_t(y))\) lies in \(L\), and since \(y\in C=\tau(D_{1/2})\), we obtain \(y\in\tau(D_L)\).
This proves \(A_t^{-1}(K)\subset K'\) for every~\(t\).
\end{proof}

\begin{prop}\label{prop:replacement-tangent}
The original curve and its normal replacement determine the same tangent vector:
\[
  [c,0,\partial_t]=[\mu\circ S,0,\partial_t]
  \qquad\text{in }\bigl(T\Psi_d(M)\bigr)_W.
\]
\end{prop}

\begin{proof}
Define a curve plot \(\omega\colon I\to\Psi_d(M)\) by
\[
  \omega(t):=A_t(c(t)).
\]
It is a plot because its total graph is the image of \(\Gamma_c\) under the diffeomorphism
\[
  I\times M\longrightarrow I\times M,
  \qquad
  (t,x)\longmapsto(t,A_t(x)),
\]
which preserves the projection to \(I\).

Since \(A_0=\id_M\), we have \(\omega(0)=c(0)=W\). We show that \(\omega\) is compactwise stationary at zero.
Fix a compact set \(K\subset M\), and choose \(K'\) as in \Cref{lem:ambient-straightening}.
For sufficiently small \(|t|\), \Cref{prop:normal-replacement} gives
\[
  c(t)\cap K'=c_0(t)\cap K'.
\]
Since \(A_t^{-1}(K)\subset K'\), we obtain
\[
  \omega(t)\cap K
  =A_t\bigl(c(t)\cap A_t^{-1}(K)\bigr)
  =A_t\bigl(c_0(t)\cap A_t^{-1}(K)\bigr)
  =A_t(c_0(t))\cap K
  =W\cap K.
\]
Thus \Cref{lem:stationary-zero} provides a plot \(\widetilde\omega\colon J\to\Psi_d(M)\) satisfying
\[
  \omega(t)=\widetilde\omega(t^3),
  \qquad
  \widetilde\omega(0)=W.
\]
Use the inverse family \(B_t\) to define
\[
  Q\colon I\times J\longrightarrow\Psi_d(M),
  \qquad
  Q(a,z):=B_a(\widetilde\omega(z)).
\]
This is a plot because its total graph is the image of \(I\times\Gamma_{\widetilde\omega}\) under the diffeomorphism
\[
  (a,z,x)\longmapsto(a,z,B_a(x))
\]
of \(I\times J\times M\), and this diffeomorphism preserves the parameter projection.

Consider the curves \(\alpha(t)=(t,t^3)\) and \(\gamma(t)=(t,0)\) in \(I\times J\).
They have the same value and derivative at zero, while
\[
  Q\circ\alpha=c,
  \qquad
  Q\circ\gamma=c_0=\mu\circ S,
\]
because \((Q\circ\alpha)(t)=B_t(\widetilde\omega(t^3))=B_t(\omega(t))=c(t)\) and \((Q\circ\gamma)(t)=B_t(W)=c_0(t)\) for every \(t\).
The colimit relation therefore identifies the two tangent classes, as claimed.
\end{proof}

\begin{prop}\label{prop:surjectivity}
The map
\[
  T_{0_W}\mu\colon T_{0_W}\Sigma
  \longrightarrow\bigl(T\Psi_d(M)\bigr)_W
\]
is surjective.
\end{prop}

\begin{proof}
Let \(\xi\in(T\Psi_d(M))_W\) be represented by \([p,u,v]\), where \(p\colon\plotdom{p}\to\Psi_d(M)\) is a plot.
Because \(\plotdom{p}\) is open in a Euclidean space, there is a smooth curve \(\eta\colon I\to\plotdom{p}\) with \(\eta(0)=u\) and \(\eta'(0)=v\).
For the curve plot \(c=p\circ\eta\), the colimit relation gives
\[
  \xi=[c,0,\partial_t].
\]
Choose \(S\) by \Cref{prop:normal-replacement}.
Then \Cref{prop:replacement-tangent} gives
\[
  \xi=[\mu\circ S,0,\partial_t]
  =T_{0_W}\mu([S,0,\partial_t]),
\]
which proves surjectivity.
\end{proof}

\maintheorem

Here we only prove that \(\Theta_W\) is bijective.
We prove that \(\Theta_W\) is a diffeomorphism in \Cref{sec:tangent-bundle}, after \Cref{thm:bundle}.

\begin{proof}[Proof that \(\Theta_W\) is bijective]
Suppose first that \(W=\varnothing\).
If a curve plot \(c\) satisfies \(c(0)=\varnothing\), then for each compact \(K\subset M\), closedness of its total graph implies that \(c(t)\cap K=\varnothing\) for all sufficiently small \(|t|\).
Indeed, otherwise there are \(t_n\to0\) and \(x_n\in c(t_n)\cap K\); a subsequence of \((x_n)\) converges to some \(x\in K\), and closedness of the total graph gives \(x\in c(0)=\varnothing\), a contradiction.
Thus every such curve is compactwise stationary at zero, and \Cref{lem:stationary-zero} shows that its tangent class is zero.
By the observation after \Cref{def:blohmann-tangent}, every tangent vector has a curve representative, so \((T\Psi_d(M))_\varnothing\) is a one-point set, and so is \(\Gamma^\infty(\varnothing,\nu_\varnothing)\). Hence \(\Theta_\varnothing\) is bijective.

Now let \(W\) be nonempty.
By \Cref{prop:induction,prop:surjectivity}, the map \(T_{0_W}\mu\) is bijective, and the compatibility identity in \Cref{prop:induction} gives
\[
  \Theta_W
  =\overline\theta_\Sigma\circ(T_{0_W}\mu)^{-1}.
\]
Hence \(\Theta_W\) is bijective.
\end{proof}

\begin{figure}[htbp]
\centering
\includegraphics[width=.92\linewidth]{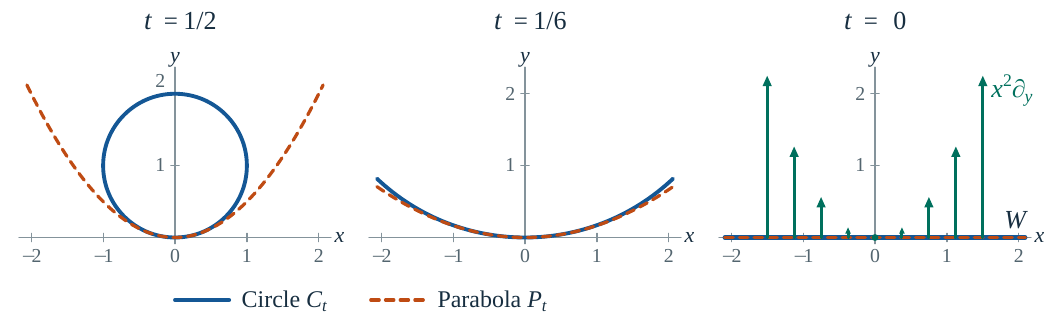}
\caption{The curves \(C_t\) and \(P_t\) for \(t=1/2\), \(t=1/6\), and \(t=0\). For \(t=0\), both coincide with the \(x\)-axis \(W\), and the arrows represent the normal derivative \((x,0)\mapsto x^2[\partial_y]\) of both families.}
\label{fig:circle-parabola}
\end{figure}

\begin{ex}\label{ex:parabolas}
Let \(C\) be the plot \(t\mapsto C_t\) of \Cref{ex:circles}, and let \(P\) be the plot \(t\mapsto P_t\) of \(\Psi_1(\R^2)\), where
\[
  P_t:=\{(x,y)\in\R^2\mid y=tx^2\}.
\]
Both \(C_0\) and \(P_0\) are the \(x\)-axis, which we denote by \(W\).
Let \((x,0)\in W\).
By \Cref{def:normal-derivative}, the value of \(\Theta_W([C,0,\partial_t])\) at \((x,0)\) is the class of \((a,b)\in T_{(x,0)}\R^2\) for any vector \((1,a,b)\) tangent to \(\Gamma_C\) at \((0,x,0)\).
At this point, the partial derivatives of the defining function \(y-t(x^2+y^2)\) of \(\Gamma_C\) with respect to \(t\), \(x\), and \(y\) are \(-x^2\), \(0\), and \(1\), so \((1,a,b)\) is tangent to \(\Gamma_C\) if and only if \(b=x^2\).
The defining function \(y-tx^2\) of \(\Gamma_P\) has the same partial derivatives at \((0,x,0)\), so the same holds for \(P\).
Since \(\partial_x\) is tangent to \(W\), the class of \((a,x^2)\) is \(x^2[\partial_y]\).
Hence both tangent vectors are sent to the same section of \(\nu_W\) (\Cref{fig:circle-parabola}):
\[
  \Theta_W([C,0,\partial_t])
  =\Theta_W([P,0,\partial_t])
  =\bigl((x,0)\mapsto x^2[\partial_y]\bigr)
  \in\Gamma^\infty(W,\nu_W).
\]
Since \(\Theta_W\) is injective by \Cref{thm:main}, it follows that
\[
  [C,0,\partial_t]=[P,0,\partial_t]
  \quad\text{in }(T\Psi_1(\R^2))_W,
\]
although \(C_t\) is a circle and \(P_t\) is a parabola for every \(t\neq0\).
\end{ex}

\section{The diffeology of the tangent bundle}\label{sec:tangent-bundle}

In this section, we prove that the fiberwise bijections \(\Theta_W\) assemble into a diffeomorphism \(\Theta\colon TX\to E_d(M)\) over \(X\) (\Cref{thm:bundle}).
Throughout, we write \(X:=\Psi_d(M)\), with \(M\) and \(d\) as in \Cref{thm:main}.
We first define the diffeology on the space of normal sections independently of the tangent bundle.

\subsection{Relative normal bundles and normal sections}\label{subsec:relative-normal}

Let \(p\colon\plotdom{p}\to X\) be a plot, and retain the projections \(\pi_p\colon\Gamma_p\to\plotdom{p}\) and \(e_p\colon\Gamma_p\to M\) from \Cref{sec:normal-derivative}.
We use the vector-bundle maps over \(\Gamma_p\) induced by the differentials, as in \Cref{subsec:canonical-normal-derivative},
\[
  D\pi_p\colon T\Gamma_p\longrightarrow\pi_p^*T\plotdom{p},
  \qquad
  De_p\colon T\Gamma_p\longrightarrow e_p^*TM.
\]

\begin{lemma}\label{lem:relative-normal-bundle}
For every plot \(p\colon\plotdom{p}\to X\), the kernel of \(D\pi_p\) and its image under \(De_p\),
\[
  V_p:=\ker D\pi_p\subset T\Gamma_p,
  \qquad
  S_p:=De_p(V_p)\subset e_p^*TM,
\]
are smooth subbundles of rank \(d\).
The quotient
\[
  \nu_p:=e_p^*TM/S_p\longrightarrow\Gamma_p
\]
is a smooth vector bundle, with quotient map \(Q_p\colon e_p^*TM\to\nu_p\), whose fiber at \((u,x)\) is canonically identified with \(T_xM/T_xp(u)\).
Moreover, for a smooth map \(f\colon\plotdom{q}\to\plotdom{p}\) from a Euclidean open set \(\plotdom{q}\), let \(q:=p\circ f\) and define
\[
  \widehat f\colon\Gamma_q\longrightarrow\Gamma_p,
  \qquad
  \widehat f(v,x):=(f(v),x).
\]
Then there is a canonical smooth vector-bundle isomorphism
\begin{equation}\label{eq:relative-normal-pullback}
  \nu_q\cong\widehat f^*\nu_p.
\end{equation}
\end{lemma}

\begin{proof}
Since \(\pi_p\) is a submersion, its differential has constant rank, so \(V_p\) is a smooth subbundle by~\cite[Theorem~10.34]{Lee13}.
The fiber of \(\pi_p\) over \(u\) is \(\{u\}\times p(u)\), and hence we have
\[
  (V_p)_{(u,x)}=\{0\}\times T_xp(u).
\]
Thus \(De_p|_{V_p}\) is fiberwise injective of rank \(d\), and the same theorem shows that its image \(S_p\) is a smooth subbundle.
In particular, we have \((S_p)_{(u,x)}=T_xp(u)\).
Extending a local frame of \(S_p\) to a local frame of \(e_p^*TM\) gives the usual smooth quotient-bundle structure on \(\nu_p\), with the asserted fibers.

By \Cref{prop:grw-is-diffeology} and its proof, the map \(q\) is a plot, and its total graph is the pullback of \(\pi_p\) along \(f\).
In particular, \(\widehat f\) is smooth.
Since \(e_q=e_p\circ\widehat f\), we have a canonical smooth bundle isomorphism
\[
  e_q^*TM\cong\widehat f^*(e_p^*TM).
\]
Under this isomorphism, we obtain
\[
  (S_q)_{(v,x)}
  =T_xq(v)
  =T_xp(f(v))
  =(\widehat f^*S_p)_{(v,x)}.
\]
Taking quotients gives \eqref{eq:relative-normal-pullback}, which sends the class of a vector in \(T_xM\) to the same class at \((f(v),x)\).
The local frames used to construct the quotient bundles show that this isomorphism and its inverse are smooth.
\end{proof}

We call \(\nu_p\) the \emph{relative normal bundle} of \(p\).
We now use these bundles to describe smooth families in the set
\[
  E_d(M):=\coprod_{W\in X}\Gamma^\infty(W,\nu_W),
  \qquad
  \Pi\colon E_d(M)\longrightarrow X,
  \qquad
  \Pi(W,s):=W.
\]

\begin{defi}\label{def:normal-section-diffeology}
A parametrization \(a\colon\plotdom{a}\to E_d(M)\), written as \(a(u)=(p(u),s_u)\), is a plot if \(p:=\Pi\circ a\) is a plot of \(X\) and the section
\[
  \widetilde a\colon\Gamma_p\longrightarrow\nu_p,
  \qquad
  \widetilde a(u,x):=s_u(x),
\]
is smooth under the fiber identification in \Cref{lem:relative-normal-bundle}.
We equip \(E_d(M)\) with this diffeology.
\end{defi}

\begin{lemma}\label{lem:normal-section-diffeology}
The conditions in \Cref{def:normal-section-diffeology} define a diffeology on \(E_d(M)\), and \(\Pi\) is smooth.
For every \(W\in X\), the subset diffeology on \(\Pi^{-1}(W)=\Gamma^\infty(W,\nu_W)\) agrees with the functional diffeology.
\end{lemma}

\begin{proof}
For a constant parametrization \(a(u)=(W,s)\), the base plot is constant, and we have
\[
  \Gamma_p=\plotdom{a}\times W,
  \qquad
  \nu_p\cong\operatorname{pr}_W^*\nu_W.
\]
The section \(\widetilde a\) is the pullback of \(s\), so it is smooth.
For a plot \(a\) and a smooth map \(f\colon V\to\plotdom{a}\), the base of \(a\circ f\) is \(q=p\circ f\).
Under \eqref{eq:relative-normal-pullback}, the section associated with \(a\circ f\) is the pullback of \(\widetilde a\) along \(\widehat f\), and hence is smooth.
Finally, let \(a\) be a parametrization and \(\{U_i\}\) an open cover of \(\plotdom{a}\) such that each \(a|_{U_i}\) is a plot. Then \(p\) is a plot by \Cref{prop:grw-is-diffeology}, and we have
\[
  \Gamma_{p|_{U_i}}=\pi_p^{-1}(U_i),
  \qquad
  \nu_{p|_{U_i}}\cong\nu_p|_{\pi_p^{-1}(U_i)}.
\]
Both the plot condition for \(p\) and smoothness of the section are local with respect to this cover.
This proves the diffeology axioms, and smoothness of \(\Pi\) follows from the definition.

If \(a\) takes values in the fiber over \(W\), its base is constant.
In that case, the section condition is exactly smoothness of the adjoint
\[
  \plotdom{a}\times W\longrightarrow\nu_W,
  \qquad
  (u,x)\longmapsto s_u(x).
\]
This is the functional diffeology on \(\Gamma^\infty(W,\nu_W)\).
\end{proof}

\subsection{The relative normal derivative}\label{subsec:relative-derivative}

The normal derivative can be expressed as a smooth bundle map over the total graph.

\begin{lemma}\label{lem:relative-normal-derivative}
For each plot \(p\colon\plotdom{p}\to X\), there is a unique smooth vector-bundle map
\[
  \kappa_p\colon\pi_p^*T\plotdom{p}\longrightarrow\nu_p
\]
over \(\Gamma_p\) such that
\begin{equation}\label{eq:relative-derivative-factorization}
  \kappa_p\circ D\pi_p=Q_p\circ De_p.
\end{equation}
For every \((u,x)\in\Gamma_p\) and \(v\in T_u\plotdom{p}\), this map satisfies
\begin{equation}\label{eq:relative-derivative-theta}
  \Theta_{p(u)}([p,u,v])(x)=\kappa_p((u,x),v).
\end{equation}
\end{lemma}

\begin{proof}
Let \((u,x)\in\Gamma_p\) and \(v\in T_u\plotdom{p}\). Since \(D\pi_p\) is fiberwise surjective, we can choose a lift \(\widetilde v\in T_{(u,x)}\Gamma_p\) of \(v\), and we set
\[
  \kappa_p((u,x),v):=Q_p(De_p(\widetilde v)).
\]
Two lifts differ by a vector in \(V_p\), whose image under \(De_p\) lies in \(S_p\).
Thus this formula is independent of the lift and defines a fiberwise linear map satisfying \eqref{eq:relative-derivative-factorization}.
Surjectivity of \(D\pi_p\) also gives uniqueness.

To prove smoothness, choose a smooth bundle metric on \(T\Gamma_p\), and let \(H_p\) be the orthogonal complement of \(V_p\).
The restriction
\[
  D\pi_p|_{H_p}\colon H_p\longrightarrow\pi_p^*T\plotdom{p}
\]
is a bijective smooth bundle map, so its inverse \(R_p\) is smooth by~\cite[Proposition~10.26]{Lee13}.
We therefore have
\[
  \kappa_p=Q_p\circ De_p\circ R_p,
\]
which proves smoothness.
Equation~\eqref{eq:relative-derivative-theta} follows from \Cref{def:normal-derivative}.
\end{proof}

\subsection{Realization of families of normal sections}\label{subsec:relative-realization}

By \Cref{lem:relative-normal-derivative}, the normal derivative at \(t=0\) of a plot \(q\colon\R\times\plotdom{p}\to X\) with \(q(0,-)=p\) is a smooth section of \(\nu_p\).
For the converse, we realize an arbitrary smooth section of \(\nu_p\) as the normal derivative of a deformation of the whole family \(p\) with one additional parameter (\Cref{lem:relative-normal-realization}).
The first step is to construct a tubular neighborhood of \(\Gamma_p\) that preserves the \(\plotdom{p}\)-coordinate.
For this purpose, we use the following result.

\begin{lemma}[{cf.~\cite[Chapter~I, Section~7, Lemma~(7.2)]{Kosinski93}; see also Lang's proof of~\cite[Chapter~IV, Theorem~5.1]{Lang99}}]\label{lem:kosinski}
Let \(f\colon A\to B\) be a local homeomorphism between paracompact Hausdorff spaces, and let \(C\subset A\) be a closed subset such that \(f(C)\) is closed in \(B\) and \(f|_C\colon C\to f(C)\) is a homeomorphism.
Then there is a neighborhood \(A'\) of \(C\) such that \(f|_{A'}\colon A'\to f(A')\) is a homeomorphism.
\end{lemma}

We may take \(A'\) to be open.
If \(f\) is a local diffeomorphism, then \(f|_{A'}\) is a diffeomorphism onto the open subset \(f(A')\).

\begin{lemma}\label{lem:relative-controlled-tube}
Let \(p\colon\plotdom{p}\to X\) be a plot, let \(\iota_p\colon\Gamma_p\hookrightarrow Y:=\plotdom{p}\times M\) be the inclusion, and let \(g\) be a Riemannian metric on \(M\).
Let \(N_p\subset e_p^*TM\) be the orthogonal complement of \(S_p\), equipped with the induced bundle metric, and let \(b_p\colon N_p\to\Gamma_p\) be its projection.
Let \(h_Y\colon Y\to[1,\infty)\) be a proper smooth exhaustion function, which exists by~\cite[Proposition~2.28]{Lee13}.
Then there are a positive smooth function \(\varepsilon\colon\Gamma_p\to(0,\infty)\) and an open embedding
\[
  \tau\colon N_{p,\varepsilon}\longrightarrow Y,
  \qquad
  N_{p,\varepsilon}
  :=\{v\in N_p\mid\|v\|<\varepsilon(b_p(v))\},
\]
such that
\begin{equation}\label{eq:relative-tube-parameters}
  \tau(0_z)=\iota_p(z),
  \qquad
  \operatorname{pr}_{\plotdom{p}}\circ\tau=\pi_p\circ b_p.
\end{equation}
For \(z=(u,x)\in\Gamma_p\) and \(v\in(N_p)_z\), the vertical derivative of \(\tau\) satisfies
\begin{equation}\label{eq:relative-tube-velocity}
  d\bigl(\tau|_{(N_{p,\varepsilon})_z}\bigr)_{0_z}(v)
  =(0,v)\in T_u\plotdom{p}\oplus T_xM.
\end{equation}
Moreover, the embedding satisfies
\begin{equation}\label{eq:relative-tube-control}
  h_Y\bigl(\iota_p(b_p(v))\bigr)\leq2h_Y(\tau(v))
  \qquad(v\in N_{p,\varepsilon}).
\end{equation}
Consequently, if \(\mathcal U_p:=\tau(N_{p,\varepsilon})\) and \(r_p:=b_p\circ\tau^{-1}\), then \(r_p(K\cap\mathcal U_p)\) has compact closure in \(\Gamma_p\) for every compact subset \(K\subset Y\).
\end{lemma}

\begin{proof}
If \(\Gamma_p\) is empty, the assertion holds for the empty bundle and the empty embedding.
We therefore assume that \(\Gamma_p\) is nonempty.
Let \(\exp^g\colon\mathcal D_g\subset TM\to M\) be the Riemannian exponential map on its open domain containing the zero section.
On the corresponding open neighborhood \(\mathcal D_p\) of the zero section in \(N_p\), define
\[
  F_p\colon \mathcal D_p\longrightarrow Y,
  \qquad
  F_p((u,x),v):=(u,\exp_x^g(v)).
\]
This map preserves the \(\plotdom{p}\)-coordinate and restricts to \(\iota_p\) on the zero section.

We first check that \(F_p\) is a local diffeomorphism near the zero section.
Under the canonical identification
\[
  \iota_p^*TY\cong\pi_p^*T\plotdom{p}\oplus e_p^*TM,
\]
we regard \(N_p\) as a subbundle of the second summand.
For \(z=(u,x)\), we claim that
\begin{equation}\label{eq:relative-normal-complement}
  T_{\iota_p(z)}Y
  =d\iota_p(T_z\Gamma_p)\oplus\bigl(\{0\}\times(N_p)_z\bigr).
\end{equation}
Indeed, if \(d\iota_p(\xi)=(0,v)\) with \(v\in(N_p)_z\), then we have \(d\pi_p(\xi)=0\), and therefore we obtain
\[
  v=De_p(\xi)\in(S_p)_z\cap(N_p)_z=\{0\}.
\]
Since \(\dim\Gamma_p=\dim\plotdom{p}+d\) and \(\operatorname{rank}N_p=\dim M-d\), comparing dimensions gives \eqref{eq:relative-normal-complement}.
Under the canonical decomposition \(T_{0_z}N_p\cong T_z\Gamma_p\oplus(N_p)_z\), the differential of \(F_p\) is given by
\[
  dF_{p,0_z}(\xi,v)=d\iota_p(\xi)+(0,v).
\]
Here we use \(d(\exp_x^g)_0=\id_{T_xM}\), which follows because \(t\mapsto\exp_x^g(tv)\) is the geodesic with initial velocity \(v\).
Thus \(dF_{p,0_z}\) is an isomorphism, and the inverse function theorem gives an open neighborhood \(A_p\subset\mathcal D_p\) of the zero section on which \(F_p\) is a local diffeomorphism.

Both \(A_p\) and \(Y\) are second-countable manifolds and hence paracompact Hausdorff spaces.
The zero section is closed in \(A_p\), since it is the zero set of the squared norm.
The restriction of \(F_p\) to this zero section identifies it with the embedded submanifold \(\Gamma_p\subset Y\), which is closed in \(Y\) because \(p\) is a plot.
\Cref{lem:kosinski} and the remark after it therefore give an open neighborhood \(\Omega_p\subset A_p\) of the zero section on which \(\tau_0:=F_p|_{\Omega_p}\) is an open embedding.

We now impose the control condition.
The open set
\[
  \Omega'_p
  :=\left\{v\in\Omega_p\ \middle|\
  h_Y(\tau_0(v))>\tfrac12h_Y\bigl(\iota_p(b_p(v))\bigr)\right\}
\]
contains the zero section.
By \Cref{lem:variable-width}, applied to the vector bundle \(N_p\to\Gamma_p\) with \(b=1\), there is a positive smooth function \(\varepsilon\colon\Gamma_p\to(0,\infty)\) with \(N_{p,\varepsilon}\subset\Omega'_p\).
The restriction \(\tau:=\tau_0|_{N_{p,\varepsilon}}\) satisfies \eqref{eq:relative-tube-parameters} and \eqref{eq:relative-tube-velocity} by construction, and it satisfies \eqref{eq:relative-tube-control} by the choice of \(\Omega'_p\).

Finally, for a nonempty compact subset \(K\subset Y\), the control condition gives
\[
  r_p(K\cap\mathcal U_p)
  \subset
  \left\{z\in\Gamma_p\ \middle|\
  h_Y(\iota_p(z))\leq2\max_Kh_Y\right\}.
\]
The set on the right is compact because \(h_Y\) is proper and \(\Gamma_p\) is closed in \(Y\).
This proves the last assertion.
\end{proof}

\begin{lemma}\label{lem:relative-normal-realization}
Let \(p\colon\plotdom{p}\to X\) be a plot and let \(\sigma\colon\Gamma_p\to\nu_p\) be a smooth section.
Then there is a plot \(q\colon\plotdom{q}:=\R\times\plotdom{p}\to X\) such that
\begin{equation}\label{eq:relative-realization}
  q(0,u)=p(u),
  \qquad
  \Theta_{p(u)}([q,(0,u),\partial_t])=\sigma_u,
\end{equation}
for every \(u\in\plotdom{p}\), where \(\sigma_u(x):=\sigma(u,x)\) for \(x\in p(u)\).
\end{lemma}

\begin{proof}
If \(\Gamma_p\) is empty, take \(q(t,u)=\varnothing\).
Otherwise, choose a proper smooth exhaustion function \(h_Y\) on \(Y\) and a Riemannian metric \(g\) on \(M\), and let \(\varepsilon\) and \(\tau\) be as in \Cref{lem:relative-controlled-tube}.
The quotient map restricts to a smooth vector-bundle isomorphism \(Q_p|_{N_p}\colon N_p\to\nu_p\).
Define a smooth section of \(N_p\) by
\[
  n:=(Q_p|_{N_p})^{-1}\circ\sigma.
\]
For \(t\in\R\) and \(z\in\Gamma_p\), set
\begin{equation}\label{eq:relative-compression}
  s_t(z):=
  \frac{t\,n(z)}
  {\sqrt{1+t^2\|n(z)\|^2/\varepsilon(z)^2}}.
\end{equation}
This expression is smooth in \((t,z)\), and it satisfies
\[
  \|s_t(z)\|<\varepsilon(z),
  \qquad
  s_0(z)=0_z,
  \qquad
  \left.\partial_t s_t(z)\right|_{t=0}=n(z).
\]
Thus the map \(t\mapsto s_t\) is a plot \(\R\to\Gamma^\infty(\Gamma_p,N_{p,\varepsilon})\).

The map
\[
  F\colon\R\times\Gamma_p\longrightarrow\R\times\plotdom{p}\times M,
  \qquad
  F(t,z):=(t,\tau(s_t(z))),
\]
is a closed embedding.
Indeed, this is the last assertion of \Cref{prop:e-smooth}, with \(M\) and \(d\) replaced by \(Y\) and \(\dim\Gamma_p\), for the closed embedded submanifold \(\Gamma_p\subset Y\), the vector bundle \(N_p\), the open embedding \(\tau\), and the plot \(t\mapsto s_t\).
\Cref{lem:relative-controlled-tube} gives the remaining hypothesis that \(r_p(K\cap\mathcal U_p)\) has compact closure for every compact subset \(K\subset Y\).
Let \(G:=F(\R\times\Gamma_p)\), and let \(P\colon G\to\R\times\plotdom{p}\) be the projection onto the first two factors.
Since \(b_p(s_t(z))=z\), the parameter identity in \eqref{eq:relative-tube-parameters} gives
\[
  P\circ F=\id_\R\times\pi_p.
\]
Since the right-hand side is a submersion and \(F\) is a diffeomorphism onto \(G\), the map \(P\) is a submersion.
Define
\[
  q(t,u):=\{y\in M\mid(t,u,y)\in G\}.
\]
Each fiber of \(P\) is a \(d\)-dimensional embedded submanifold of the slice \(\{(t,u)\}\times M\), and it is closed in this slice because \(G\) is closed.
Thus each \(q(t,u)\) belongs to \(\Psi_d(M)\), and the total graph of \(q\) is \(G\).
This proves that \(q\) is a plot.

At \(t=0\), we have \(F(0,(u,x))=(0,u,x)\), which gives \(q(0,u)=p(u)\).
Fix \(z=(u,x)\in\Gamma_p\).
By \Cref{def:normal-derivative}, \(\Theta_{p(u)}([q,(0,u),\partial_t])(x)\) is the class of the \(M\)-component of any lift of \(\partial_t\) to \(\Gamma_q\) at \((0,u,x)\).
By \eqref{eq:relative-tube-velocity} and \eqref{eq:relative-compression}, the curve \(t\mapsto F(t,z)\) in \(\Gamma_q\) has velocity \((1,0,n(z))\) at \(t=0\), and this velocity is such a lift.
Hence we have
\[
  \Theta_{p(u)}([q,(0,u),\partial_t])(x)=Q_p(n(z))=\sigma(u,x).
\]
For an empty fiber \(p(u)\), both sides of the second identity in \eqref{eq:relative-realization} are the unique empty section.
This proves \eqref{eq:relative-realization}.
\end{proof}

Although the radius \(\varepsilon\) in \Cref{lem:relative-controlled-tube} need not be bounded below by a positive constant, formula~\eqref{eq:relative-compression} keeps \(s_t\) inside \(N_{p,\varepsilon}\) for every \(t\), with no boundedness or support condition on \(\sigma\).

\subsection{Identification of the total space}\label{subsec:bundle-identification}

\bundletheorem

\begin{proof}
By the bijectivity of \(\Theta_W\) proved in \Cref{sec:normal-derivative}, the map \(\Theta\) is a bijection over \(X\).
We first prove that it is smooth.
For a plot \(p\colon\plotdom{p}\to X\), denote the canonical map to the tangent colimit by
\[
  Tp\colon T\plotdom{p}\longrightarrow TX,
  \qquad
  Tp(u,v):=[p,u,v].
\]
By the colimit diffeology in \Cref{def:blohmann-tangent}, it suffices to show that \(\Theta\circ Tp\) is smooth for every \(p\).
Let \(\operatorname{pr}\colon T\plotdom{p}\to\plotdom{p}\) be the tangent-bundle projection, and write \(\overline p:=p\circ\operatorname{pr}\) for the base plot of \(\Theta\circ Tp\).
Its domain is a Euclidean open set under \(T\plotdom{p}\cong\plotdom{p}\times\R^{\dim\plotdom{p}}\).
By \Cref{lem:relative-normal-bundle}, the relative normal bundle of \(\overline p\) is identified with the pullback of \(\nu_p\) along
\[
  \widehat{\operatorname{pr}}\colon\Gamma_{\overline p}\longrightarrow\Gamma_p,
  \qquad
  \widehat{\operatorname{pr}}((u,v),x):=(u,x).
\]
Under this identification, \eqref{eq:relative-derivative-theta} expresses the section associated with \(\Theta\circ Tp\) as
\[
  ((u,v),x)\longmapsto\kappa_p((u,x),v).
\]
The map \(((u,v),x)\mapsto((u,x),v)\) from \(\Gamma_{\overline p}\) to \(\pi_p^*T\plotdom{p}\) is smooth, as is \(\kappa_p\) by \Cref{lem:relative-normal-derivative}.
Consequently, this formula defines a smooth section of the pullback bundle.
By \Cref{def:normal-section-diffeology}, the map \(\Theta\circ Tp\) is smooth, which proves smoothness of \(\Theta\).

Next, let \(a\colon\plotdom{a}\to E_d(M)\) be a plot, and write \(a(u)=(p(u),s_u)\).
The associated section \(\sigma\colon\Gamma_p\to\nu_p\), given by \(\sigma(u,x)=s_u(x)\), is smooth.
Apply \Cref{lem:relative-normal-realization} to obtain a plot \(q\colon\R\times\plotdom{a}\to X\) satisfying \eqref{eq:relative-realization}.
The map
\[
  j\colon\plotdom{a}\longrightarrow T(\R\times\plotdom{a}),
  \qquad
  j(u):=((0,u),\partial_t|_{(0,u)}),
\]
is smooth, so \(b:=Tq\circ j\colon\plotdom{a}\to TX\) is smooth.
For \(u\in\plotdom{a}\), the realization identity~\eqref{eq:relative-realization} gives
\[
  \Theta(b(u))
  =\Theta([q,(0,u),\partial_t])
  =\bigl(q(0,u),\Theta_{q(0,u)}([q,(0,u),\partial_t])\bigr)
  =(p(u),s_u)
  =a(u).
\]
Since \(\Theta\) is bijective, we have \(b=\Theta^{-1}\circ a\).
This proves smoothness of \(\Theta^{-1}\), and hence \(\Theta\) is a diffeomorphism.
\end{proof}

\begin{proof}[Proof of \Cref{thm:main}]
By \Cref{thm:bundle}, the map \(\Theta\) is a diffeomorphism over \(X\), so its restriction \(\Theta_W\) is a diffeomorphism from \((T\Psi_d(M))_W\) onto \(\Pi^{-1}(W)\), each with the subset diffeology.
By \Cref{lem:normal-section-diffeology}, the subset diffeology on \(\Pi^{-1}(W)=\Gamma^\infty(W,\nu_W)\) is the functional diffeology.
\end{proof}

Although the proofs use metrics and tubular neighborhoods, the diffeology on \(E_d(M)\) and the map \(\Theta\) do not depend on these choices, since their definitions involve none of them.

Following Christensen and Wu~\cite[Definition~3.1]{ChristensenWu23}, a \emph{diffeological vector pseudo-bundle} over a diffeological space \(B\) is a smooth map \(\pi\colon E\to B\) from a diffeological space \(E\), together with a vector-space structure on each fiber, such that fiberwise addition, scalar multiplication, and the zero section are smooth.
For two such pseudo-bundles \(\pi_i\colon E_i\to B\), a \emph{bundle map over \(B\)} is a smooth map \(F\colon E_1\to E_2\) that satisfies \(\pi_2\circ F=\pi_1\) and is linear on each fiber~\cite[Definition~3.4]{ChristensenWu23}.
A bundle map is an \emph{isomorphism over \(B\)} if it admits an inverse bundle map; equivalently, it is a diffeomorphism over \(B\) that is fiberwise linear.

Since \(TX\) is a colimit in diffeological spaces, its fibers carry no vector-space structure a priori.
The following corollary shows that the identification with normal sections provides a smooth linear structure compatible with the differentials of all plots, and that it is the only such structure.

\begin{cor}\label{cor:tangent-vector-operations}
There is a unique vector-space structure on each fiber \((TX)_W\) for which \(Tp\) is fiberwise linear for every plot \(p\colon\plotdom{p}\to X\).
With these structures, the canonical map
\[
  \Theta\colon TX\longrightarrow E_d(M)
\]
is an isomorphism of diffeological vector pseudo-bundles over \(X\).
\end{cor}

\begin{proof}
We first check that \(E_d(M)\to X\) is a diffeological vector pseudo-bundle.
We equip \(E_d(M)\times_XE_d(M)\) with the subset diffeology of the product~\cite[1.55 and~1.33]{IglesiasZemmour13}.
A plot of this fiber product is a pair \((a_1,a_2)\) of plots of \(E_d(M)\) with the same base plot \(p\).
If \(a_i\) corresponds to the smooth section \(\sigma_i\) of \(\nu_p\), then \(a_1+a_2\) corresponds to \(\sigma_1+\sigma_2\), so addition is smooth.
If a plot \(a\) of \(E_d(M)\) with base plot \(p\) corresponds to \(\sigma\), and \(h\colon\plotdom{p}\to\R\) is smooth, then \(u\mapsto h(u)a(u)\) corresponds to \((h\circ\pi_p)\sigma\), so scalar multiplication is smooth.
For every plot \(p\), the composite of \(p\) with the zero section corresponds to the zero section of \(\nu_p\), so the zero section is smooth.

By \Cref{thm:bundle}, these operations induce smooth operations on \(TX\).
Since \(\Theta\) is fiberwise linear for the induced vector-space structures, it is an isomorphism of diffeological vector pseudo-bundles.
For each plot \(p\colon\plotdom{p}\to X\), equation~\eqref{eq:relative-derivative-theta} and fiberwise linearity of \(\kappa_p\) also show that \(Tp\colon T\plotdom{p}\to TX\) is fiberwise linear.

It remains to prove uniqueness on a fixed fiber \((TX)_W\).
If \(W=\varnothing\), then \((TX)_W\) is a one-point space by \Cref{thm:main}, so there is nothing to prove.
Let \(W\) be nonempty, and use the controlled tube \(\tau\colon\mathcal N_\varrho\to M\) of \Cref{lem:controlled-tube} and the normal-graph map \(\mu\) of \Cref{subsec:normal-model} for this \(W\).
Let \(\xi_1,\xi_2\in(TX)_W\), and choose \(\eta_1,\eta_2\in T_{0_W}\Sigma\) with \(\xi_i=T_{0_W}\mu(\eta_i)\) by \Cref{prop:surjectivity}.
Put \(n_i:=\theta_\Sigma(\eta_i)\in\Gamma^\infty(W,N)\) for \(i=1,2\), and define
\[
  a\colon\R^2\longrightarrow\Sigma,
  \qquad
  a(t_1,t_2)(w)
  :=\frac{t_1n_1(w)+t_2n_2(w)}
  {\sqrt{1+\|t_1n_1(w)+t_2n_2(w)\|^2/\varrho(w)^2}}.
\]
Its adjoint \(\ad(a)\) is smooth and takes values in \(\mathcal N_\varrho\), so \(a\) is a plot of \(\Sigma\) with \(a(0)=0_W\).
Under the identification \(0_W^*V(\mathcal N_\varrho)\cong N\), we have \(d\ad(a)_{(0,w)}(\partial_{t_i},0)=n_i(w)\).
By \Cref{rem:blohmann-formula}, we obtain \(\theta_\Sigma([a,0,\partial_{t_i}])=n_i=\theta_\Sigma(\eta_i)\).
Since \(\theta_\Sigma\) is injective, we have \([a,0,\partial_{t_i}]=\eta_i\), and applying \(T_{0_W}\mu\) gives \(\xi_i=[\mu\circ a,0,\partial_{t_i}]\).
Consequently, every vector-space structure on \((TX)_W\) for which the restriction of \(T(\mu\circ a)\) to \(T_0\R^2\) is linear satisfies
\[
  \xi_1+\xi_2=[\mu\circ a,0,\partial_{t_1}+\partial_{t_2}],
  \qquad
  \lambda\xi_1=[\mu\circ a,0,\lambda\partial_{t_1}]
  \quad(\lambda\in\R).
\]
The right-hand sides do not depend on the vector-space structure, which proves uniqueness.
\end{proof}

\begin{cor}\label{cor:sections-over-plots}
For every plot \(p\colon\plotdom{p}\to X\), there is a canonical diffeomorphism
\[
  \Gamma^\infty(\plotdom{p},p^*TX)
  \cong\Gamma^\infty(\Gamma_p,\nu_p),
\]
where \(p^*TX:=\plotdom{p}\times_XTX\) carries the subset diffeology of \(\plotdom{p}\times TX\), and both section spaces carry the functional diffeology.
\end{cor}

\begin{proof}
A smooth section of \(p^*TX\to\plotdom{p}\) is equivalently a smooth map \(b\colon\plotdom{p}\to TX\) satisfying \(\pi_X\circ b=p\).
By \Cref{thm:bundle} and \Cref{def:normal-section-diffeology}, the map \(\Theta\circ b\) corresponds exactly to a smooth section of \(\nu_p\).
This gives the canonical bijection in the statement.
By \Cref{thm:bundle}, a family \((b_\alpha)_{\alpha\in A}\) of such sections, parametrized by a Euclidean open set \(A\), is a plot on the left if and only if \((\alpha,u)\mapsto\Theta(b_\alpha(u))\) is a plot of \(E_d(M)\).
Its base plot \(q:=p\circ\operatorname{pr}_{\plotdom{p}}\) has total graph \(A\times\Gamma_p\), and \(\nu_q\) is the pullback of \(\nu_p\) by \eqref{eq:relative-normal-pullback}.
Thus \Cref{def:normal-section-diffeology} identifies the plot condition with smoothness of the corresponding section family \(A\times\Gamma_p\to\nu_p\), which is the plot condition of the functional diffeology on the right.
\end{proof}

\section*{Acknowledgments}
The second author would like to thank Takuya Sakasai for his valuable guidance and continuous support as supervisor.
The second author is also grateful to Katsuhiko Kuribayashi for many insightful discussions and helpful advice, and to Toshiyuki Kobayashi for his generous support and encouragement as supporting supervisor in the WINGS-FMSP program.
The second author thanks the Max Planck Institute for Mathematics in Bonn for its hospitality during the visit in which the discussions leading to this work took place; this visit was supported by WINGS-FMSP (World-leading Innovative Graduate Study Program for Frontiers of Mathematical Sciences and Physics) at the University of Tokyo.
The second author was supported by JSPS Research Fellowships for Young Scientists and JSPS KAKENHI Grant Number JP24KJ0881.

\section*{Declaration of generative AI and AI-assisted technologies in the manuscript preparation process}
During the preparation of this work, the second author used ChatGPT (OpenAI), Claude (Anthropic), and Gemini (Google) for the purpose of improving the English expression.
After using these tools, the authors reviewed and edited the content as needed and take full responsibility for the content of this publication.

\bibliographystyle{alpha}
\bibliography{grw_tangent}

\end{document}